\documentclass[11pt,a4paper]{article}
\usepackage[T1]{fontenc}
\usepackage{lmodern}
\usepackage[utf8]{inputenc}
\usepackage[english]{babel}
\usepackage[margin=26mm]{geometry}
\usepackage{amsmath,amssymb,amsthm}
\usepackage{authblk,array,booktabs,microtype,needspace}
\usepackage{xcolor}
\usepackage{tikz}
\usepackage{adjustbox}
\usepackage{placeins}
\usepackage[hidelinks]{hyperref}
\usepackage{cleveref}
\hypersetup{pdftitle={Homomorphism bounds for partial t-trees of prescribed odd girth},pdfauthor={Meirun Chen, Gary MacGillivray, Reza Naserasr, Shahla Nasserasr}}
\newtheorem{theorem}{Theorem}[section]
\newtheorem{lemma}[theorem]{Lemma}
\newtheorem{proposition}[theorem]{Proposition}
\newtheorem{corollary}[theorem]{Corollary}

\newcommand{\address}[2][]{\affil[#1]{#2}}
\title{Homomorphism bounds and the fractional chromatic number of partial $t$-trees}
\author[1]{Meirun Chen}
\author[2]{Gary MacGillivray}
\author[3,4]{Reza Naserasr}
\author[5]{Shahla Nasserasr}
\address[1]{School of Mathematics and Statistics, Xiamen University of Technology, Xiamen, Fujian 361024, China. mrchen@xmut.edu.cn.}
\address[2]{University of Victoria, British Columbia, Canada}
\address[3]{Universit\'e de Paris, IRIF, CNRS, F-75013 Paris, France. reza@irif.fr}
\address[4]{School of Mathematical Sciences, Zhejiang Normal University, Jinhua 321004, China}
\address[5]{Rochester Institute of Technology, NY, USA}
\date{\today}

\renewenvironment{abstract}
  {\small\begin{quote}\noindent\textbf{\abstractname.}\enspace\ignorespaces}
  {\end{quote}}
\begin{document}
	\maketitle
	
	\begin{abstract}
For $t\geq2$ and an odd integer $g\geq3$, we characterize the finite graphs that admit a homomorphism from every graph of treewidth at most $t$ and odd girth at least $g$, extending earlier work of the first and third authors.

For each $k\geq1$, every partial $3$-tree of odd girth at least $2k+3$ admits a homomorphism to the odd Kneser graph $K(2k+1,k)$ and hence has fractional chromatic number at most $2+1/k$. No proper subgraph of $K(2k+1,k)$ bounds this class. At odd girth $2k+1$, we construct a planar subcubic graph of pathwidth three with fractional chromatic number greater than $2+1/k$, so it does not map to $K(2k+1,k)$. The third author conjectured that every planar graph of odd girth at least $2k+3$ also maps to $K(2k+1,k)$. Among planar graphs of odd girth $2k+3$, pathwidth at most three and maximum degree at most four, the fractional chromatic number has supremum $2+1/k$.

For $t\geq2$ and odd $g$ at least a sufficiently large absolute multiple of $\log(t+1)$, we obtain the fractional chromatic bound $\chi_f\leq2+O(\log(t+1)/g)$ for partial $t$-trees of odd girth at least $g$. A matching lower bound holds already for graphs of pathwidth at most $t$.
\end{abstract}
	
	
	\section{Introduction}
	A \emph{homomorphism} from $G$ to $B$ is a map $V(G)\to V(B)$
	preserving adjacency. We write $G\to B$ when such a map exists and
	call $B$ a \emph{bound} for a class if every graph in the class maps
	to $B$. The \emph{odd girth} of a graph is either the length of a shortest
	odd cycle, or infinity if the graph is bipartite. It gives a first
	necessary condition for a homomorphism.
	\begin{lemma}
		If $G\to B$, then the odd girth of $G$ is at least that of $B$.
	\end{lemma}
	\begin{proof}
		The image of an odd cycle is a closed odd walk of the same length,
		and every closed odd walk contains an odd cycle.
	\end{proof}
	
	For $t\geq2$ and odd $g\geq3$, let $\mathcal T_{t,g}$ be the class
	of graphs of treewidth at most $t$ and odd girth at least $g$.
	Graphs of treewidth at most $t$ are also called \emph{partial $t$-trees}.
	The first and third authors~\cite{CN20} characterized the bounds of odd girth $g$ for this class. We extend their characterization to all finite targets (\Cref{G-main}).
	A homomorphism to the Kneser graph $K(p,q)$ assigns a $q$-subset of
	$[p]$ to each vertex, with disjoint sets at adjacent vertices.
	The least possible ratio $p/q$ is the fractional chromatic number,
	denoted by $\chi_f$. In particular, $K(5,2)$ is the Petersen graph.
	
	At treewidth two, Goddard and Xu~\cite{GX16} proved that every graph
	of finite odd girth $2k+1$ has fractional chromatic number $2+1/k$.
	Beaudou, Foucaud and Naserasr~\cite{BFN17} proved the stronger
	statement that $K(2k+1,k)$ bounds $\mathcal T_{2,2k+1}$.
	
	For every $k\geq1$, we prove that $K(2k+1,k)$ bounds
	$\mathcal T_{3,2k+3}$ and that the odd-girth threshold is best possible.
	The third author conjectured that every planar graph of odd girth at
	least $2k+3$ maps to $K(2k+1,k)$~\cite[Conjecture~3.3]{N13}.
	Since every partial $3$-tree is $K_5$-minor-free, our result
	supports the conjecture that the same odd Kneser bound holds for all
	$K_5$-minor-free graphs. One may ask more generally whether it holds
	for every graph of odd girth at least $2k+3$ with no odd $K_5$ minor.

	For integers $\ell\geq k\geq1$, the third author also
	asked for a smallest subgraph of the projective cube $PC(2k)$ to which
	every planar graph of odd girth at least $2\ell+1$ maps~\cite{N13}.
	For every $k\geq1$, the cycle $C_{2k+1}$ bounds the planar
	graphs of odd girth at least $4k+3$~\cite[Corollary~5]{Nas26JJ}.
	Since $PC(2k)$ has odd girth $2k+1$, a shortest odd cycle of $PC(2k)$
	is a smallest such bound. In a companion paper in preparation~\cite{circular-companion},
	we prove that every partial $3$-tree of odd girth at least $6k-1$ maps
	to $C_{2k+1}$, and we construct a partial $3$-tree of odd girth $6k-3$
	that does not map to $C_{2k+1}$. Thus, for $k\geq3$, replacing planarity by the exclusion of a $K_5$ minor
	changes which subgraphs of $PC(2k)$ bound the graphs of odd girth
	at least $4k+3$.
	
	For odd $g\geq5$, the supremum of $\chi_f$ on $\mathcal T_{3,g}$
	is $2+2/(g-3)$. This value is sharp even among planar graphs of
	pathwidth at most three and maximum degree at most four.

	For general treewidth, we prove
	that the supremum of $\chi_f-2$ on $\mathcal T_{t,g}$ has order
	$\log(t+1)/g$ whenever $g$ is at least a sufficiently large absolute
	multiple of $\log(t+1)$. The implicit constants are absolute, and
	the lower bound already holds at pathwidth at most $t$
	(\Cref{prop:frac-width}).
	
	A \hyperref[glossary:notation]{glossary of the notation}
	appears before the references.

	\section{Preliminaries and earlier results}
	All graphs are finite and simple. We write $[m]=\{1,\ldots,m\}$
	and $\alpha(G)$ for the maximum size of an independent set in $G$.
	The distance $d_G(u,v)$ is either the length of a shortest $u,v$-path in
	$G$, or infinity if $u$ and $v$ belong to different components.
	The distance between two vertex sets is the minimum distance
	between their vertices.
	A \emph{thread} is a path whose internal vertices have degree two.
	
	A \emph{tree decomposition} of $G$ consists of a tree and a subset of
	$V(G)$ at each node, called its bag. Every vertex lies in a bag, each
	edge has both ends in a common bag, and the nodes whose bags contain
	a given vertex induce a subtree. The width is the largest bag size
	minus 1. The \emph{treewidth} of $G$ is the minimum width of a tree
	decomposition. When the indexing tree is a path, we have a
	\emph{path decomposition}, and minimizing over these decompositions
	gives the \emph{pathwidth}.
	
	A $t$-tree starts with $K_{t+1}$ and repeatedly adds a vertex whose
	earlier neighbours are precisely the vertices of a $t$-clique.
	Any partial $t$-tree can be completed to a $t$-tree, after adding
	isolated vertices if it has fewer than $t+1$ vertices. A \emph{$t$-tree ordering} of a partial $t$-tree $G$ is an ordering of
	the vertices of $G$ obtained by restricting a construction order of a
	$t$-tree containing $G$. The vertices of the initial $(t+1)$-clique
	may be taken in any order. A partial $t$-tree may have several such
	orderings. In particular, if $|V(G)|\leq t$, every ordering of $V(G)$
	is obtained by embedding $G$ in the initial clique.  
	
	For fixed $t\geq2$ and odd $g\geq5$, the class of partial $t$-trees of
	odd girth at least $g$ has a finite bound of odd girth $g$
	by the restricted duality theorem
	of Ne\v{s}et\v{r}il and Ossona de Mendez~\cite{NOdM08}.
	When the source threshold equals the target odd girth, a
	characterization for partial $2$-trees was given in~\cite{BFN17}
	and extended to partial $t$-trees in~\cite{CN20}. In particular,
	partial $3$-trees of odd girth at least $2k+1$ map to the
	projective cube $PC(2k)$. Its vertices are the subsets of $[2k+1]$
	identified with their complements, with two vertices adjacent
	when representatives differ in one element.
	
	The order $2^{2k}$ of this cube is best possible. Sen, Sun and
	the third author constructed a planar graph of odd girth $2k+1$
	with $2^{2k}$ vertices pairwise joined by walks of length $2k-1$
	\cite{NSS16}. The graph has treewidth at most three
	\cite[Theorem~6.12]{CN20}. A homomorphism identifying two of
	these vertices would give a closed odd walk of length $2k-1$ in
	the target. Thus every target of odd girth $2k+1$ for this
	example needs at least $2^{2k}$ vertices.
	
	For source odd girth two higher, the third author
	conjectured~\cite[Conjecture~3.3]{N13} that every planar graph of odd girth at least $2k+3$ maps to $K(2k+1,k)$. For $k=2$, the target is the Petersen graph,
	and Dvo\v{r}\'ak, \v{S}krekovski and Valla~\cite{DSV08} proved that
	planar graphs of odd girth at least nine map to it.
	
	The fractional chromatic number $\chi_f(G)$ is the minimum total
	weight of a nonnegative weighting of the independent sets in which
	the sets containing each vertex have total weight at least $1$. Summing these weights
	over the vertices gives $\chi_f(G)\geq |V(G)|/\alpha(G)$ for nonempty
	$G$. If $G$ maps to $K(2k+1,k)$, then for each element of
	$[2k+1]$ the vertices whose images contain it form an independent
	set. These $2k+1$ independent sets, with weight $1/k$ each, give
	$\chi_f(G)\leq 2+1/k$.
	
	
	
	\section{A criterion for homomorphism bounds}\label{sec:general}
	
	Completing a partial $t$-tree fills in edges between vertices that
	may be far apart in the original graph. Requiring their images to
	be adjacent would discard homomorphisms. Instead we prescribe two
	walk lengths between the images, one even and one odd. The two
	lengths add up to the odd girth under consideration, so a single
	weight records them both. The equal-girth case of this extension
	criterion appeared in~\cite[Theorem~4.3]{CN20}.
	
	We fix an odd integer $g=2\ell+1\geq3$. The edges of a weighted
	graph $T$ have weights in $\{1,\ldots,\ell\}$. Its
	\emph{$g$-expansion} $X_g(T)$ replaces each edge $uv$ of weight $p$
	by two $u,v$-paths, of lengths $p$ and $g-p$. All internal vertices
	are new and distinct across paths. Thus each edge is replaced by a
	cycle of length $g$. Complementing a weight means interchanging
	these two path lengths.
	
	An assignment $\varphi:V(T)\to V(B)$ is a \emph{realization} in $B$
	if it extends to a homomorphism $X_g(T)\to B$. Equivalently, for
	each edge $uv$ of weight $p$, there are walks in $B$ of lengths
	$p$ and $g-p$ between $\varphi(u)$ and $\varphi(v)$. These walks
	may repeat vertices and edges, and their ends may coincide. They
	can be chosen independently, since the expanded paths have
	distinct internal vertices.
	
	Following~\cite{CN20}, we call $T$ \emph{$g$-wide} when its
	$g$-expansion has no odd cycle shorter than $g$. For a triangle,
	we may choose either path length on each edge so that the sum of
	the three chosen lengths $p,q,r$ is even. The triangle is $g$-wide
	if and only if
	\begin{equation}\label{cyc:even-length-test}
		p\leq q+r,\qquad q\leq r+p,\qquad r\leq p+q,\qquad
		p+q+r\leq2g.
	\end{equation}
	Indeed, its other odd cycles have lengths $g-p+q+r$,
	$p+g-q+r$, $p+q+g-r$ and $3g-p-q-r$.
	For the original weights, which are at most $\ell$, an even sum
	therefore requires precisely the triangle inequalities, whereas
	an odd sum requires precisely a sum of at least $g$. The latter
	condition also implies the triangle inequalities.
	
	The triangle test suffices throughout a $t$-tree. The reason is
	that a path through a vertex whose neighbours form a clique can be
	shortened through that clique with its parity preserved. We give the
	argument, following the expansion method of~\cite[Section~3]{CN20}.
	
	\begin{lemma}\label{G-expansion}
		Suppose $T$ is a weighted $t$-tree, where $t\geq2$, and every triangle
		of $T$ is $g$-wide. Then $X_g(T)$ has treewidth at most $t$ and
		odd girth $g$. The same conclusion holds for a weighted clique
		of order between two and $t+1$.
	\end{lemma}
	\begin{proof}
		First consider two paths in the expansion of a triangle, from
		$u$ to $v$ and from $v$ to $w$, with lengths $a,b$. Of the two
		$u,w$-paths, we write $c$ for the length with parity opposite to $a+b$.
		The triangle is $g$-wide, so $a+b+c\geq g$. The other $u,w$-path
		has length $g-c\leq a+b$ and the same parity as $a+b$.
		
		We take the $t$-tree ordering given by the construction of $T$.
		If $T$ is a clique on at most $t$ vertices, any ordering will do.
		We delete vertices in reverse order until only an edge remains.
		At each deletion the remaining neighbours of the deleted vertex
		form a clique. An odd cycle shorter than $g$ in the expansion
		cannot lie in a single expanded edge. If it uses the deleted
		vertex, its two incident expanded paths can therefore be replaced
		by a path between two distinct neighbours, of the same parity and
		no greater length, as above. The result is an odd closed walk of
		length less than $g$ in the smaller expansion, and hence contains
		an odd cycle of length less than $g$. Repeating this would give
		such a cycle in the expansion of one edge, which is $C_g$.
		This is impossible. Since every expanded edge itself contains
		$C_g$, the odd girth is exactly $g$.
		
		For treewidth, we start with the usual decomposition of $T$.
		For each new path $u x_1\cdots x_{m-1}v$, we attach $\{u,x_{m-1},v\}$ directly to an old bag containing
		$u,v$, followed by the bags $\{u,x_i,x_{i+1}\}$ for
		$i=m-2,m-3,\ldots,1$. All new bags have size at most three.
		Paths of length $1$ require no new bag.
		The resulting decomposition has width at most $t$.
	\end{proof}
	
	In particular, a weighted clique is $g$-wide exactly when each of
	its triangles is $g$-wide. A \emph{$t$-bag} of a $(t+1)$-clique
	is obtained by omitting one vertex. We regard weighted cliques and
	their assignments up to simultaneous relabelling of the vertices.
	The second condition below is called \emph{closure under extension}.
	
	\begin{theorem}\label{G-main}\label{G-base-form}
		For $t\geq2$ and $g=2\ell+1\geq3$, a finite graph $B$ bounds the
		partial $t$-trees of odd girth at least $g$ if and only if, for
		each $g$-wide weighted $t$-clique $Y$, there is a collection
		$\mathcal F(Y)$ of realizations in $B$ with the following properties.
		\begin{enumerate}
			\item At least one collection is nonempty.
			\item Every realization in $\mathcal F(Y)$ extends across each
			$g$-wide weighted $(t+1)$-clique containing $Y$, so that its
			restriction to every $t$-bag $Z$ belongs to $\mathcal F(Z)$.
		\end{enumerate}
	\end{theorem}
	\begin{proof}
		\emph{Sufficiency.}
		One chosen realization supplies a starting point for every pattern.
		From a $t$-clique $Y$, adjoin a vertex with all new weights $\ell$
		and omit one old vertex. The two $t$-cliques before and after this
		replacement are bags of a $g$-wide clique, since every new triangle
		has weights $\ell,\ell,p$. After $t$ replacements we reach the
		all-$\ell$ clique. Any two patterns are therefore joined by a
		sequence of such common-bag steps through the all-$\ell$ clique.
		Closure transfers a realization at each step in either direction.
		
		For a partial $t$-tree $G$ of odd girth at least $g$, we complete
		it to a $t$-tree $T$, first adjoining isolated vertices to $G$ if it
		has fewer than $t+1$ vertices. We fix a construction order of $T$,
		which induces a $t$-tree ordering of the original $G$.
		We give each completion edge $uv$ weight
		\[
		\min\{d_G(u,v),\ell\}.
		\]
		These weights satisfy the triangle inequalities. If a triangle
		has an edge of weight $\ell$, its sum is at least $2\ell$, so an
		odd sum is at least $g$. If all its weights are less than $\ell$,
		shortest paths in $G$ give a closed walk of their total length;
		an odd total is again at least $g$. Thus every triangle, and hence
		every clique used in the construction, is $g$-wide.
		
		We realize the first $t$ vertices of $T$ and extend to the last
		vertex of its initial clique. We then follow the chosen order.
		The earlier neighbours in $T$ of each subsequent vertex form a
		$t$-bag of an already
		realized clique. The extension property chooses its image while
		preserving the condition on all new $t$-bags. Every edge of $G$
		has weight $1$, so the resulting vertex map is a homomorphism
		from $G$ to $B$ after restriction to its original vertices.
		
		\emph{Necessity.}
		Suppose that $B$ bounds the class. For a $g$-wide weighted
		$t$-clique $Y$, we retain precisely the assignments on $Y$ that
		extend to the expansion of every finite weighted $t$-tree built
		from $Y$ by adjoining $g$-wide $(t+1)$-cliques. Here $Y$ is the prescribed bag of the initial $(t+1)$-clique.
		
		A failed assignment has a finite witness, namely a tree to whose
		expansion it does not extend. There are only finitely many
		assignments $V(Y)\to V(B)$, so we can test all the failures at once.
		For each we attach one witnessing tree to $Y$, using fresh vertices
		outside $Y$. We may also attach a clique whose new edges
		have weight $\ell$. By \Cref{G-expansion}, the resulting expansion
		has treewidth at most $t$ and odd girth $g$, and so maps to $B$.
		Its restriction to $Y$ avoids every rejected assignment. Thus
		$\mathcal F(Y)$ is nonempty and consists of realizations.
		
		To verify extension, consider a retained assignment on $Y$ and
		a $g$-wide $(t+1)$-clique $X$ containing it. At each $t$-bag $Z$
		of $X$, we attach a witnessing tree for every assignment on $Z$
		that is not retained. This is still a finite weighted $t$-tree
		built from $Y$. The retained assignment extends to its expansion,
		and the restriction to each bag $Z$ is retained, since all its
		rejected assignments have been excluded by their witnesses.
	\end{proof}
	
	For $t=3$, the chosen realizations are simply triples of target
	vertices on weighted triangles. The sufficiency proof also works
	for an infinite target, because each source graph is finite.
	Finiteness of the target is used only in the necessity proof, to
	attach finitely many witnessing trees.
	
	\section{Bounds by odd Kneser graphs}\label{sec:kneser-app}

	We now turn to the odd Kneser graphs, where a homomorphism assigns to each vertex a $k$-subset of a common palette of $2k+1$ colours and adjacent vertices receive disjoint sets.

	\begin{theorem}\label{thm:main}
		For every positive integer $k$, every partial $3$-tree of odd girth at least $2k+3$ admits a homomorphism to $K(2k+1,k)$.
	\end{theorem}
	
	Throughout this section $g=2k+3$. Our aim is to map the given partial $3$-tree $G$
	to $K(2k+1,k)$. As in the proof of \Cref{G-base-form}, we work with a weighted
	$3$-tree completion $T$ of $G$. Each edge of $G$ has weight $1$ in $T$, so one
	of its two threads in $X_g(T)$ is the original edge itself. A homomorphism
	from $X_g(T)$ to the Kneser graph therefore restricts to a homomorphism on $G$.

	We give each edge of $T$ a \emph{label} $r$ equal to half the length of its
	even thread. Its two threads then have lengths $2r$ and $g-2r$, and its weight
	is the smaller of these lengths. Conversely, an edge of weight $p$ has label
	$p/2$ if $p$ is even and $(g-p)/2$ if $p$ is odd.

	Suppose the ends $u,v$ of an edge of $T$ with label $r$ are assigned the $k$-sets
	$A,B$, respectively. This assignment extends over the two threads precisely when
	there is a walk from $A$ to $B$ in the Kneser graph of length $2r$ and another
	of length $g-2r$. Since the threads have distinct internal vertices, a choice
	of such walks for each edge of $T$ gives a homomorphism on the whole expansion.

	This observation allows us to express the extension condition as a map between
	labelled graphs. On the set of vertices of $K(2k+1,k)$, we give each unordered
	pair $A,B$ (allowing $A=B$) every label $r\in\{0,1,\ldots,k+1\}$ for which these two walks
	exist. We say that $A,B$ \emph{realize} each such label. A map from $V(T)$
	to the $k$-sets is then label-preserving if the images of the ends of every
	edge of $T$ realize its label. By the preceding observation, these maps are
	exactly the assignments that extend to homomorphisms from $X_g(T)$ to $K(2k+1,k)$.

	For $k$-sets $A,B$, the \emph{set distance} $|A-B|=|B-A|$ is the
	number of elements of $A$ that must be exchanged to obtain $B$.
	A walk in $K(2k+1,k)$ is a sequence of $k$-sets in which consecutive sets are disjoint.
	The two ends of a two-step walk are therefore $k$-subsets of the same
	$(k+1)$-set, the complement of the middle set, and differ by at most one exchange.
	Thus a walk of length $2r$ from $A$ to $B$ gives $|A-B|\le r$.
	On a walk of length $g-2r$ from $A$ to $B$, the set reached after the first step
	is disjoint from $A$. Each of the remaining $k+1-r$ pairs of steps can
	introduce at most one element of $A\cap B$, and all these elements belong
	to the final set $B$. Hence $|A\cap B|\le k+1-r$, or equivalently $|A-B|\ge r-1$.
	The following lemma shows that these two bounds suffice.
	
	\begin{lemma}\label{A-relabelling}
		A triangle with labels $r,s,t$ is $g$-wide if and only if the labels
		satisfy the triangle inequalities and $r+s+t\leq g$. Two $k$-sets
		$A,B$ realize label $r$ if and only if
		\begin{equation}\label{eq:mark}
			r\in\{|A-B|,|A-B|+1\}.
		\end{equation}
	\end{lemma}
	\begin{proof}
		For the triangle we apply \eqref{cyc:even-length-test} to the
		three even lengths $2r,2s,2t$ and divide by two.
		
		Two vertices with a common neighbour are $k$-subsets of its
		$(k+1)$-element complement, so a walk of length two changes at most
		one element. Conversely, one element can be exchanged in two steps,
		through the complement of the union of the old and new sets.
		The shortest even walk from $A$ to $B$ therefore has length
		$2|A-B|$.
		
		The first neighbour on an odd walk from $A$ to $B$ misses
		$A\cap B$. The remaining even walk has length at least
		$2|A\cap B|$, and equality is possible by choosing that neighbour
		to contain $B-A$. Thus the shortest odd walk has length
		$2|A\cap B|+1$. Either walk can be lengthened by two by
		backtracking. The two required walks exist precisely when
		$|A-B|\leq r\leq |A-B|+1$.
	\end{proof}
	
	\subsection{Balanced triangle realizations}\label{sec:kneser-general}
	
	For two $k$-sets $A,B$ at set distance $d=|A-B|$, the shortest even
	and odd walks between them have lengths $2d$ and $2(k-d)+1$, respectively.
	These lengths add up to $2k+1$, while the two threads have total length
	$g=2k+3$. The two labels realized by $A,B$ correspond to the two ways
	to account for the extra two steps. For label $d$ the even walk has
	minimum length and the odd walk is two steps longer than its minimum.
	For label $d+1$ it is the even walk that takes the two extra steps.

	When $A=B$, the shortest even walk has length zero and the shortest
	odd closed walk has length $2k+1$, the odd girth of the target.
	The two labels are then $0$ and $1$, with respective weights $0$ and $2$.
	For label $0$, the walk of length zero at $A$ is paired with a closed
	walk of length $g$.
	
	Consider a triangle whose three edges have weight $2$, and suppose that a fourth vertex is joined to its three vertices by edges of weight $1$. In the Petersen graph the pairs $\{1,2\},\{1,3\},\{2,3\}$ realize the triangle. Any two meet in one element and hence realize label $1$, corresponding to weight $2$. The fourth vertex needs a pair disjoint from all three, and $\{4,5\}$ serves.
	
	The triple $\{1,2\},\{1,3\},\{1,4\}$ also realizes the triangle, since any two of its pairs are at distance two in the Petersen graph. This realization cannot extend to the fourth vertex because no two-element subset of $[5]$ is disjoint from all three pairs. Although the pairwise distances are the same in both triples, the elements that occur at least twice form the set $\{1,2,3\}$ in the first triple and $\{1\}$ in the second.
	
	Suppose the $k$-sets $A_1,A_2,A_3$ realize the labels $s_{ij}$ on the
	edges $v_iv_j$ of a $(2k+3)$-wide triangle. We call the set of elements belonging to at least two of these three sets the \emph{majority set}
	\[
	M=(A_1\cap A_2)\cup(A_1\cap A_3)\cup(A_2\cap A_3).
	\]
	For any three $k$-subsets of $[2k+1]$, the majority size satisfies
	\[
	\left\lfloor k/2\right\rfloor\le |M|\le\left\lfloor 3k/2\right\rfloor.
	\]
	Indeed, the three sets have $3k$ memberships in total. Each element
	of $M$ contributes either two or three, and each element outside $M$
	contributes at most $1$. Hence
	$2|M|\le 3k\le 3|M|+(2k+1-|M|)$.
	
	For each edge $v_iv_j$, we define its \emph{excess} by
	$\varepsilon_{ij}=s_{ij}-|A_i-A_j|$. By \eqref{eq:mark}, each excess
	is either $0$ or $1$, so $\varepsilon=\varepsilon_{12}+\varepsilon_{13}+\varepsilon_{23}$
	counts the edges of excess $1$. We call a realization \emph{balanced}
	if it satisfies one of the four conditions below. When $|M|=k$,
	balance imposes no restriction on the edge excesses.
	\begin{equation*}\tag{R}\label{eq:R}
		\begin{aligned}
			1.\quad & |M|=k.\\
			2.\quad & |M|=k-1 \text{ and } \varepsilon\in\{1,2\}.\\
			3.\quad & |M|=k+1 \text{ and } \varepsilon\in\{0,3\}.\\
			4.\quad & |M|=k+1,\quad \varepsilon_{ij}=1,\quad
			\varepsilon_{ih}=\varepsilon_{jh}=0,\quad
			\text{and } A_h\subseteq A_i\cup A_j.
		\end{aligned}
	\end{equation*}
	The fourth condition of \eqref{eq:R} depends on which edge has excess $1$.
	For example, the three subsets $A_1=\{1,2,3\}$, $A_2=\{1,2,4\}$ and
	$A_3=\{3,4,5\}$ of $[7]$ have empty triple intersection and majority
	set $M=\{1,2,3,4\}$, of size $k+1$ for $k=3$. If $v_1v_2$ is the only
	edge with excess $1$, the condition fails because $5\in A_3$ lies
	outside $A_1\cup A_2$. If instead $v_1v_3$ is the only such edge,
	the condition holds because $A_2\subseteq A_1\cup A_3$.
	
	\subsubsection{Complementary pairs of elements}
	
	To choose the fourth set, we reduce the extension problem inductively in $k$.
	Two elements are \emph{complementary with respect to $A_1,A_2,A_3$}
	if each of the three sets contains exactly one of them. Deleting both
	elements then leaves three $(k-1)$-sets on a ground set of size $2(k-1)+1$.
	The labels on the new edges guide the choice of which member of the pair
	to reserve for $A_4$. Once this choice is made and the labels are adjusted,
	a fourth set for the reduced problem gives one for the original problem
	by adjoining the reserved element.
	
	We first partition the elements of $[2k+1]$ according to their
	membership in $A_1,A_2,A_3$. An element belongs to $C_0$ if it
	lies either in all three sets or in none of them. For $i\in\{1,2,3\}$, an element belongs to $C_i$ if either $A_i$ alone contains it or $A_i$ alone omits it.
	
	Two elements form a complementary pair precisely when they belong
	to the same class and exactly one of them lies in $M$. Thus, within
	each $C_q$, we pair elements of $C_q\cap M$ with elements of
	$C_q\setminus M$ until one of these two parts is exhausted.
	The number of pairs formed in $C_q$ is
	$a_q=\min\{|C_q\cap M|,|C_q\setminus M|\}$.
	
	For each $i$, let $R_i$ be the set of unpaired elements of $A_i$.
	Each complementary pair chosen above contains exactly one element of each $A_i$, so the
	three sets $R_1,R_2,R_3$ have the same size, which we denote by $r$. Removing a complementary pair decreases both $k$ and $|M|$ by $1$, so their difference $b=k-|M|$ is preserved.
	
	\begin{lemma}\label{lem:normal}
		For a balanced realization, the unpaired sets have the following
		forms, up to renaming the ground-set elements.
		\[
		\begin{array}{c|c|ccc}
			b & \text{unpaired elements} & R_1&R_2&R_3\\ \hline
			0&\{1\}&\varnothing&\varnothing&\varnothing\\
			1&\{1,2,3\}&\{1\}&\{2\}&\{3\}\\
			-1&\{1,2,3,4,5\}&\{2,3\}&\{1,3\}&\{1,2\}
		\end{array}
		\]
		For distinct $i,j\in\{1,2,3\}$,
		\begin{equation}\label{eq:old-pairs}
			k=a_0+a_1+a_2+a_3+r,\qquad
			s_{ij}=a_i+a_j+|b|+\varepsilon_{ij}.
		\end{equation}
	\end{lemma}
	\begin{proof}
		For $i=1,2,3$, the elements that belong only to $A_i$ form $A_i-M$,
		and those that belong to both other sets but are absent from $A_i$
		form $M-A_i$. These are the two parts of $C_i$ that we pair.
		Since $|A_i-M|-|M-A_i|=|A_i|-|M|=b$, all elements of $C_i$
		are paired when $b=0$. When $b=1$, one element belonging only to
		$A_i$ remains. When $b=-1$, one element belonging to both other
		sets remains.

		In $C_0$ we pair elements belonging to none of the three sets with
		elements belonging to all three. To count the unpaired elements here,
		observe that the ground set contains $2k+1-|M|$ elements
		outside $M$ and $|M|$ inside, a difference of $1+2b$. The three classes
		$C_1,C_2,C_3$ together account for $3b$ of this difference.
		Thus $C_0$ has $1-b$ more elements belonging to none of the sets
		than to all three. Since $1-b\geq0$, precisely $1-b$ elements
		of $C_0$ remain unpaired, all outside the three sets. This gives
		the three rows of the table.

		Each $A_i$ contains one element from every complementary pair and
		$r$ unpaired elements, giving the formula for $k$. The table gives
		$|R_i-R_j|=|b|$. A complementary pair contributes one element to
		$A_i-A_j$ exactly when it lies in $C_i$ or $C_j$, so
		$|A_i-A_j|=a_i+a_j+|b|$. Adding the edge excess
		$\varepsilon_{ij}$ gives the formula for $s_{ij}$.
	\end{proof}
	
	We call a labelled triangle \emph{flat} if one edge label is the sum of
	the other two. Viewed as side lengths, the three labels then give a
	triangle whose vertices lie on a line.

	Consider the fourth case of \eqref{eq:R}, and let $v_iv_j$ be the unique edge of excess $1$.
	Since $b=-1$ in this case, \Cref{lem:normal} shows that every element belonging
	only to $A_h$ is paired. Each such element belongs to $C_h$, and each complementary
	pair in $C_h$ contains exactly one such element. Thus $|A_h-(A_i\cup A_j)|=a_h$.
	Substituting $b=-1$ and the three edge excesses in \eqref{eq:old-pairs} gives
	\begin{equation}\label{eq:flat}
		s_{ih}+s_{jh}-s_{ij}=2a_h=2|A_h-(A_i\cup A_j)|.
	\end{equation}
	Hence $A_h\subseteq A_i\cup A_j$ exactly when $s_{ij}=s_{ih}+s_{jh}$.
	The other two triangle inequalities are strict by \eqref{eq:old-pairs}.
	
	\subsection{Choosing the fourth set}
	
	Consider a $g$-wide labelled $K_4$ with vertices $v_1,v_2,v_3,v_4$. Suppose that assigning $A_i$ to $v_i$ for $i=1,2,3$ gives a balanced realization of the triangle $v_1v_2v_3$. We seek a $k$-set $A_4$ for $v_4$ that realizes the three incident labels and makes each new triangle balanced. We first choose members of complementary pairs for the fourth set. Removing these pairs leaves at most five elements on which the choice is still to be made. Once we have made that choice, we restore the pairs and check the containment required in the fourth case of \eqref{eq:R}.

	\subsubsection{Assigning the complementary pairs}
	
	\begin{lemma}\label{lem:pair-reduction}
		Given a balanced triangle in a $g$-wide labelled $K_4$, one can remove complementary pairs, each with a specified member for $A_4$,
		until the three remaining sets have size $k'\leq2$. Subtracting the
		contributions of these pairs leaves nonnegative integer labels that
		satisfy the triangle inequalities and have sum at most $2k'+3$ on
		each triangle. The prescribed triangle still satisfies \eqref{eq:mark} and
		\eqref{eq:R} at size $k'$, allowing label zero.
	\end{lemma}
	\begin{proof}
		For $S\subseteq V(K_4)$, let $\delta(S)$ denote the set of edges with exactly one end in $S$.
		Fix a complementary pair $\{x,y\}$. Each of $A_1,A_2,A_3$ contains exactly one of $x,y$.
		Once we choose which member to include in $A_4$, the pair determines the cut $\delta(S)$, where
		$S=\{v_i:x\in A_i\}$, so that $V(K_4)-S=\{v_i:y\in A_i\}$.
		The pair contributes $1$ to the set distance on each edge of $\delta(S)$ and $0$ on every other edge. A pair in $C_0$ has one member in all three prescribed sets and one in none. If $A_4$ takes the common member, all four vertices receive it and the cut is empty. If $A_4$ takes the other member, the cut isolates $v_4$. For a pair in $C_i$, the member outside $M$ belongs only to $A_i$, while the member in $M$ belongs to the other two prescribed sets. Thus the vertices receiving the member outside $M$ are either $v_i$ alone or $v_i$ together with $v_4$, according to the choice for $A_4$. The entries below are the resulting cuts.
		\[
		\begin{array}{c|cc}
			\text{class of the pair}&\text{$A_4$ takes the member in $M$} & \text{$A_4$ takes the member outside $M$}\\ \hline
			C_0 & \varnothing & \delta(\{v_4\})\\
			C_i & \delta(\{v_i\}) & \delta(\{v_i,v_4\})\quad (i=1,2,3).
		\end{array}
		\]
		
		\emph{Representing the labels by cuts.} Consider an edge $v_iv_j$ and a complementary pair whose choice for $A_4$ gives the cut $D$. If the edge lies in $D$, its ends receive different members of the pair, so deleting the pair decreases $|A_i-A_j|$ by $1$. If the edge lies outside $D$, its ends receive the same member and $|A_i-A_j|$ stays the same. To preserve the excess $s_{ij}-|A_i-A_j|$, we therefore decrease $s_{ij}$ by $1$ precisely when $v_iv_j\in D$. This rule also determines the reduced labels on the edges at $v_4$ before the rest of $A_4$ has been chosen.
		
		We seek coefficients $c_D\geq0$ for the eight cuts in the table such that
		\[
		s_{ij}=\sum_{D:\,v_iv_j\in D}c_D \qquad (1\leq i<j\leq4).
		\]
		With this representation, subtracting $1$ from $c_D$ makes exactly the required change to all six labels. Thus, whenever $c_D\geq1$ and a pair of the corresponding class is available, we can remove that pair using the choice for $A_4$ indicated in the table. Following~\cite[proof of Theorem~6.8]{CN20}, we allow fractional coefficients in the representation and use only whole units to remove pairs.
		
		We also require $\sum_D c_D=g/2$. This gives the perimeter bound on every triangle, since a cut meets a triangle in at most two edges. The empty cut is included in this total even though it contributes to no edge label. After removing one pair, the total is $g/2-1$, so the same argument bounds each reduced perimeter by $g-2=2(k-1)+3$, as required for sets of size $k-1$.
		
		The sets $A_1,A_2,A_3$ are already fixed on the triangle $v_1v_2v_3$. The two cuts listed in each row of the table correspond to the two choices for $A_4$, so they contain the same edges of this triangle. In row $C_i$ ($i=1,2,3$), both cuts contain precisely the two triangle edges incident with $v_i$. In row $C_0$, both miss all three triangle edges. Thus, if $W_q$ denotes the sum of the two coefficients in row $C_q$, the label of $v_iv_j$ is $s_{ij}=W_i+W_j$. These three equations determine $W_1,W_2,W_3$, and subtracting their sum from $g/2$ gives $W_0$. For $\{i,j,h\}=\{1,2,3\}$, we obtain
		\begin{equation}\label{eq:cut-parameters}
		W_i=\frac{s_{ij}+s_{ih}-s_{jh}}2,\qquad
		W_0=\frac{g-s_{12}-s_{13}-s_{23}}2.
		\end{equation}
		
		For each class $C_q$, we now know the sum $W_q$ of its two cut coefficients. Write $x_q$ for the coefficient of the cut obtained when $A_4$ takes the member outside $M$. The other cut then has coefficient $W_q-x_q$. The labels on the three edges incident with $v_4$ determine $x_1,x_2,x_3$ once $x_0$ is chosen. On the triangle $v_jv_hv_4$, a cut contributes to $s_{j4}+s_{h4}-s_{jh}$ only if it separates $v_4$ from both $v_j$ and $v_h$, in which case its coefficient is counted twice. The table gives exactly two such cuts, $\delta(\{v_4\})$ and $\delta(\{v_i,v_4\})$, with coefficients $x_0$ and $x_i$. Hence
		\begin{equation}\label{eq:cut-split}
		x_i=\frac{s_{j4}+s_{h4}-s_{jh}}2-x_0.
		\end{equation}
		Thus only $x_0$ remains free. Conversely, substituting these expressions into the sum of the cut coefficients on $v_iv_4$ gives $(W_i-x_i)+x_0+x_j+x_h=s_{i4}$ for each $i$.
		
		Barahona and Mahjoub~\cite[Corollary~3.10]{BM86} give a general existence result for such coefficients. For $K_4$, their result says that if the edge labels satisfy the triangle inequalities and each triangle has perimeter at most $g$, then the six-dimensional vector $(2s_{ij}/g)_{1\leq i<j\leq4}$ is a convex combination of the incidence vectors of cuts. Its coordinate for each edge $v_iv_j$ of $K_4$ is the label $s_{ij}$ of that edge multiplied by $2/g$. Multiplying the coefficients of this combination by $g/2$ gives the required cut sums. To decide how many complementary pairs to remove from each class, we now choose a particular representation in which every coefficient is a multiple of $1/2$.
		
		\emph{Choosing the cut coefficients.} The eight cuts of $K_4$ listed in the table are the empty cut, the four cuts that isolate a vertex, and the three cuts that separate two vertices from the other two. The empty cut occurs when $A_4$ takes the common member of a pair in $C_0$. Its coefficient $W_0-x_0$ counts toward the total $g/2$ and contributes $0$ to every edge label. It remains to choose $x_0$ so that all eight cut coefficients are nonnegative. Both coefficients in row $C_q$ are nonnegative precisely when $0\leq x_q\leq W_q$. Substitution from \eqref{eq:cut-split} gives four interval conditions on $x_0$, namely
		\[
		x_0\in[0,W_0]\cap
		\bigcap_{i=1}^3
		\left[
		\frac{s_{j4}+s_{h4}-s_{jh}}2-W_i,
		\frac{s_{j4}+s_{h4}-s_{jh}}2
		\right].
		\]
		The triangle inequalities on the prescribed triangle give $W_i\geq0$ for $i=1,2,3$, and its perimeter bound gives $W_0\geq0$. The four intervals
		meet pairwise: comparing an upper endpoint
		with $0$ gives a triangle inequality; comparing a lower endpoint
		with $W_0$ gives a perimeter bound. Comparing the lower endpoint
		for $i$ with the upper endpoint for $j$ gives
		$s_{j4}\leq s_{ij}+s_{i4}$. Let $L$ be the largest of the four left endpoints. The interval beginning at $L$ meets each of the other three, so every right endpoint is at least $L$. Since every left endpoint is at most $L$, all four intervals contain $L$. Every endpoint is either an integer or a half-integer.
		We choose its smallest integer if it contains one; otherwise it
		is a single half-integer, which is the required choice of $x_0$.
		The resulting coefficients are all multiples of $1/2$.
		
		\emph{Removing pairs.} In class $C_q$ we first assign the member in $M$ to $A_4$ for as many pairs as possible, up to $\lfloor W_q-x_q\rfloor$. Among the remaining pairs we assign the member outside $M$ for as many as possible, up to $\lfloor x_q\rfloor$. We remove each assigned pair and record its chosen member for restoration. The priority given to the member in $M$ and our choice of $x_0$ will be used when we check flatness after restoration. Each
		assignment subtracts $1$ from its cut coefficient and from every
		label on that cut. We denote the resulting quantities by primes.
		If the prescribed sets now have size $k'$, then $2k'+1$ elements
		remain and the coefficients sum to $(2k'+3)/2$. The remaining
		labels are integers, since we subtracted whole units from the old
		labels. As cut sums they lie between zero and $\lfloor(2k'+3)/2\rfloor=k'+1$.
		On a triangle a cut meets either zero or two edges, so the triangle
		inequalities and the perimeter bound $2k'+3$ still hold. We apply
		\eqref{eq:mark} and \eqref{eq:R} to the reduced sets as numerical
		conditions. In particular, a zero label requires equal sets.
		
		On any triangle where all three choices have been made, exactly one
		member of a removed pair belongs to the majority. Deleting the pair
		decreases both the set size and the majority size by $1$. It also
		subtracts the same amount from a label and its set distance. Thus $b$ and every excess are unchanged. Any required
		flatness on the old triangle also survives: by \eqref{eq:flat}, the
		class that could destroy it contains no pair.
		
		\emph{Counting the remaining pairs.} Each prescribed set now consists of its $r$ unpaired elements and one member of each complementary pair still present. Thus $k'=r+\text{(number of remaining pairs)}$. We compare the number $a_q$ of pairs originally in class $C_q$ with the number $\lfloor W_q-x_q\rfloor+\lfloor x_q\rfloor$ that its two coefficients permit us to remove.
		By \eqref{eq:old-pairs} and \eqref{eq:cut-parameters},
		\[
		W_0-a_0=r+(3-3|b|-\varepsilon)/2,\qquad
		W_i-a_i=(|b|+\varepsilon)/2-\varepsilon_{jh}.
		\]
		The coefficients are multiples of $1/2$. If $W_q\geq a_q+1/2$,
		then the two integer parts suffice for all $a_q$ pairs. At $W_q=a_q$, the only possible loss comes from splitting the last
		unit into two halves. In that case one pair remains, with residual
		coefficients $1/2,1/2$. The only smaller
		value is $W_i=a_i-1/2$ when $b=0$ and the only excess is on
		$v_jv_h$. Its integer parts then leave one pair.
		
		For $b=-1$, every pair is assigned. Equality $W_i=a_i$ can
		occur only opposite a sole excess, where flatness gives $a_i=0$.
		For the other rows, the displayed differences give the following
		possibilities, with at most one pair left in each listed class:
		\[
		\begin{array}{c|c|l}
			b&\varepsilon&\text{classes that may retain a pair}\\ \hline
			1&1&\text{the class opposite the sole excess}\\
			1&2&C_0\\
			0&1&\text{the class opposite the sole excess}\\
			0&2&\text{the two classes opposite the excesses}\\
			0&3&C_0.
		\end{array}
		\]
		
		The remaining case is $b=\varepsilon=0$. Here only $C_1,C_2,C_3$ can have a
		pair left. If all
		three did, then all three $x_i$ and all three $W_i-x_i$ would
		have fractional part $1/2$, since $W_i=a_i$. The integer edge
		sum $(W_i-x_i)+x_0+x_j+x_h=s_{i4}$ would force $x_0$ to be
		nonintegral. But $x_0$ and all $W_i-x_i$ would be positive,
		so we could decrease $x_0$ slightly and increase each $x_i$
		by the same amount. This contradicts the uniqueness of a
		nonintegral choice. Thus at most two pairs remain. By \Cref{lem:normal}, $r=0,1,2$ for $b=0,1,-1$, respectively. When $b=0$, at most two pairs remain. When $b=1$, at most one remains, and when $b=-1$, all have been removed. In each case $k'\leq2$, as claimed.
	\end{proof}
	
	\subsubsection{Completing the fourth set}
	
	\begin{lemma}\label{lem:balanced-extension}
		Every balanced realization on $v_1,v_2,v_3$ extends to a realization
		of each containing $g$-wide labelled $K_4$ in which all three new
		triangles are balanced.
	\end{lemma}
	\begin{proof}
		We use the pairs and cut coefficients chosen in
		\Cref{lem:pair-reduction}. On the $2k'+1$ remaining elements, we
		continue to write $A_1,A_2,A_3$ for the prescribed sets. We write $q=(q_1,q_2,q_3)$, with
		$q_i=s'_{i4}$, for the new labels. The empty set works for $k'=0$. When $k'=1$ we are choosing one of
		three singletons. A triangle with a repeated singleton has $b=0$. A triangle with three distinct singletons has $b=1$
		and requires a label sum of either four or five. If $q_i=0$, then
		we copy $A_i$, since the triangle inequalities give $q_j=s'_{ij}$
		for $j\ne i$. The triangle opposite $v_i$ repeats the old assignment,
		and the other two new triangles have a repeated singleton.
		
		For positive $q_i$, each label two forbids its own singleton.
		Two new labels equal to $1$ forbid the third singleton when their
		old ends are distinct and the edge between those ends has label $1$.
		These are all the exclusions by the perimeter bound. When either one
		or two new labels equal $2$, at most two singletons are forbidden. With three equal new labels, all three
		singletons could be forbidden only if the old sets were distinct
		and all old labels were $1$ (by the perimeter bound when all
		$q_i=2$). Such an old triangle is not balanced.
		
		For $k'=2$ we abbreviate the set $\{i,j\}$ to $ij$. If $b=0$, then
		two pairs remain, in distinct classes that we may call $C_1,C_2$.
		Each has coefficients $1/2,1/2$, so together they contribute
		exactly one to every $q_i$. The remaining coefficients sum to
		$7/2-2=3/2$, giving $q_i\in\{1,2\}$. We may write the three sets
		as $13,24,23$. We use $23$ for $q_3=1$ and $14$ for $q_3=2$.
		Both sets are at distance $1$ from $13,24$. On each new triangle
		exactly one member of each remaining pair belongs to the majority set,
		so $b=0$.
		
		For $b=1$ the three unpaired singletons are accompanied by just one
		pair, with coefficients $1/2,1/2$.
		It contributes $1/2$ to each $q_i$, so all three new labels
		belong to $\{1,2,3\}$. Up to renaming vertices and elements,
		$A_1=12$ and $A_2=13$. When the pair is in $C_3$, we have $A_3=45$ with labels $2,2,2$ on
		$v_1v_2,v_1v_3,v_2v_3$. When it is in $C_0$, we have $A_3=14$ with
		labels $1,2,2$ on the same edges. We may exchange the first two vertices to have
		$q_1\leq q_2$. The entries below give the fourth set directly.
		\[
		\begin{array}{c|ccc|ccc}
			&\multicolumn{3}{c|}{A_3=45}&\multicolumn{3}{c}{A_3=14}\\
			(q_1,q_2)&q_3=1&q_3=2&q_3=3&q_3=1&q_3=2&q_3=3\\ \hline
			(1,1)&14&14&12&12&23&23\\
			(1,2)&14&14&12&14&25&25\\
			(2,2)&45&23&23&14&25&25\\
			q_2=3&24&24&-&45&45&-
		\end{array}
		\]
		Only triples giving $7$-wide triangles are needed. Since $s'_{23}=2$,
		the perimeter bound gives $q_2+q_3\leq5$, explaining the dashes.
		Distinct pairs have distance $1$ when they intersect and $2$ when
		they are disjoint. On triangles with $b=1$ the
		entries give $\varepsilon\in\{1,2\}$.
		In the left half, a new triangle with $b=-1$ has three excesses.
		In the right half, such a triangle has none. For example, when $A_3=14$ and $q=(1,1,3)$, the set
		$23$ meets $12,13$ and misses $14$. On the triangle with sets
		$12,13,23$, all three elements are majority elements and all
		three labels equal the distances. The other two triangles have $b=0$.
		Thus none of these choices requires a flatness check.
		
		It remains to treat $k'=2$, $b=-1$, the row of
		\Cref{lem:normal} consisting of the three pairs of a three-element set.
		Now
		$A_i=\{1,2,3\}-\{i\}$, the elements $4,5$ are unused, and
		$s'_{ij}=1+\varepsilon_{ij}$. The following choices give the indicated distances and values of $b$.
		\[
		\begin{array}{c|c|l}
			A_4 & (|A_4-A_i|,|A_4-A_j|,|A_4-A_h|)&
			\text{triangles on which }b\ne0\\ \hline
			A_i       &(0,1,1)& jh4:\ b=-1\\
			\{i,4\}   &(2,1,1)& jh4:\ b=1\\
			\{4,5\}   &(2,2,2)& \text{every new triangle}:\ b=1
		\end{array}
		\]
		Here $jh4$ denotes the triangle $v_jv_hv_4$. In the first two rows
		its total excess is $\varepsilon_{jh}+q_j+q_h-2$.
		If we copy $A_i$ and $jh4$ has total excess $1$, then it must
		also be flat in the original labels. We check this below.
		
		A zero label forces the choice $A_4=A_i$. The triangle inequalities
		then give $q_j=s'_{ij}$ and $q_h=s'_{ih}$. For positive labels
		there are three possibilities.
		\begin{itemize}
			\item For $q=(1,1,1)$ we copy the set opposite an old edge of zero
			excess if there is one. If all three excesses equal $1$, then
			we may copy any $A_i$.
			\item If some label is $1$ and some label is larger, then we index the vertices so that $q_h$
			is a largest label. For new labels $1,3,3$, the two old edges joining ends with different
			new labels would both have label two by the triangle inequality.
			Since $\varepsilon\ne2$, the third old edge would also have label two, giving
			a triangle of perimeter eight. Thus at most one new label equals three. The set
			$\{h,4\}$ realizes the labels, and the excess on $ij4$ is
			either $1$ or $2$ unless $q_i=q_j=1$ and $\varepsilon_{ij}=0$.
			In this exception $q_h=2$, since $q_h=3$ would force
			$\varepsilon_{ih}=\varepsilon_{jh}=1$ and $\varepsilon=2$. We copy a set
			$A_i$ opposite an edge $jh$ of zero excess. At least one of the
			two indices qualifies because $\varepsilon\ne2$.
			\item If all three labels are at least two, then we use $\{4,5\}$
			unless some $q_j=q_h=2$ and $\varepsilon_{jh}=0$, in which case
			we use $\{i,4\}$. For $\{4,5\}$ the excess on $ij4$ is
			$\varepsilon_{ij}+q_i+q_j-4$. The exception is exactly when this
			vanishes, and the perimeter bound makes it at most two.
		\end{itemize}
		By the displayed distances, the required labels are realized.
		Only a copy can produce $b=-1$ on a new triangle. In the cases where
		$jh4$ then has just one excess, its reduced labels are $1,1,2$.
		
		\smallskip\noindent\emph{Putting the pairs back.}
		Each assigned pair contributes one element to $A_4$. As observed
		above, restoration preserves $b$ and every excess on every triangle.
		Consequently, a new triangle remains balanced except
		possibly when a copied set creates a new triangle with $(b,\varepsilon)=(-1,1)$.
		Its reduced labels are $1,1,2$; we must check that equality in the
		triangle inequality survives restoration.
		
		There is a simple way to read this equality from the cuts. On any
		triangle, the two incident labels at a vertex minus the opposite
		label count twice the coefficients of cuts isolating that vertex.
		Flatness therefore asks that no restored pair separate the vertex
		opposite the excess from the other two. On the copied triangle $jh4$
		the two possible tests, up to exchanging $j,h$, are
		\[
		\begin{array}{c|c|c}
			\text{edge with excess}&\text{vertex opposite it}
			&\text{sum that must vanish before reduction}\\ \hline
			jh &4& x_0+x_i\\
			h4 &j& (W_j-x_j)+x_h .
		\end{array}
		\]
		The priority rule has a useful consequence. If a first
		coefficient is still at least $1$ after the reduction, then all
		pairs of that class used the first cut. Consequently, if its
		second coefficient is now zero, it was zero before the reduction.
		
		\smallskip\noindent\emph{Excess on the old edge $jh$.}
		Here $q_j=q_h=1$. If $q=(1,1,1)$,
		then all three old excesses are $1$ by the choice of copied set.
		By \eqref{eq:cut-split} every residual second coefficient
		is zero and each $W'_i-x'_i=1$. Hence all three original
		$x_i=0$ for $i=1,2,3$. The original $x_0$ is integral since $x'_0=0$. If $x_0\geq1$,
		then $x_0-1$ would also be feasible, contradicting minimality. In the other case $q_i=0$
		and the sole old excess is on $jh$. Old flatness gives
		$a_i=W_i=0$, and the residual coefficients of $C_0$ are $3/2,0$.
		Thus $x_i=0$ originally, and the preceding observation applied
		to $C_0$ gives $x_0=0$ as well.
		
		\smallskip\noindent\emph{Excess on a new edge $h4$.}
		Here $q_j=1$, $q_h=2$ and $\varepsilon_{jh}=0$. Also
		$\varepsilon_{ij}=0$. For $q_i=0$ this follows from $q_j=s'_{ij}$,
		and for $q_i>0$ it is the mixed-label case in which we copied $A_i$.
		Thus the old triangle has either no excess or just one, on $ih$. In the
		latter case old flatness gives $a_j=W_j=0$. The residual
		coefficients in $C_h$ are $1,0$, so $x_h=0$ as required.
		
		Finally, if $\varepsilon=0$ on the old triangle, then $q_i=q_j=1$, and we
		may copy either $A_i$ or $A_j$. The residual edge labels give
		$x'_0=1/2$. The only zero residual coefficients are
		$W'_i-x'_i$, $W'_j-x'_j$ and $x'_h$. The original $x_0$ is nonintegral, so our choice rule says that
		it is the only feasible value. Every original coefficient that
		has a positive remainder is positive. Increasing $x_0$ could
		therefore be blocked only by $x_h=0$, while decreasing it could
		be blocked only if either $W_i-x_i=0$ or $W_j-x_j=0$. We copy
		$A_i$ if $W_j-x_j=0$, and $A_j$ otherwise. This gives the
		required flat triangle in the original labels, completing the proof.
	\end{proof}
	
	\subsubsection{Proof of the odd Kneser bound}
	
	\begin{proof}[Proof of \Cref{thm:main}]
	For each $g$-wide weighted triangle $Y$, let $\mathcal F(Y)$ consist of its balanced realizations in $K(2k+1,k)$. We verify the two conditions of \Cref{G-base-form}.
	First consider the triangle with all three labels equal to $1$. Its threads have lengths $2$ and $g-2$. An odd cycle in its expansion either uses both threads of one edge or traverses all three edges using at least one thread of length $g-2$. In either case its length is at least $g$, so the triangle is $g$-wide. Assigning the same $k$-set to all three vertices realizes the labels. The majority then has size $k$, so this realization belongs to $\mathcal F(Y)$ for this triangle $Y$.
	
	Now fix any realization in $\mathcal F(Y)$ and any containing $g$-wide weighted $K_4$. By \Cref{lem:balanced-extension}, the realization extends to the fourth vertex so that its restriction to each new triangle $Z$ belongs to $\mathcal F(Z)$. Thus \Cref{G-base-form}, applied with $t=3$, gives the required homomorphism.
	\end{proof}

	\subsection{Independent sets and cuts}\label{sec:kneser-cuts}
	
	The same $2k+1$ independent sets that give the fractional colouring
	also describe cuts with an independent side. For a vertex set $S$,
	we write $\delta(S)$ for the edges with exactly one end in $S$.
	For a weighting $w$ and a set $S$ in its domain, $w(S)$ denotes
	the sum of the weights on $S$.
	
	\begin{corollary}\label{cor:weighted-independent-cuts}
		For every integer $k\geq1$ and every partial $3$-tree $G$ of
		odd girth at least $2k+3$,
		there are independent sets $I_1,\ldots,I_{2k+1}$ such that every
		vertex belongs to exactly $k$ of them and every edge belongs to
		exactly $2k$ of the cuts $\delta(I_1),\ldots,\delta(I_{2k+1})$.
		Consequently, for every nonnegative vertex weighting $w$, some
		independent set $I$ satisfies
		\[
		w(I)\geq\frac{k}{2k+1}w(V(G)),
		\]
		and for every nonnegative edge weighting $c$, some independent
		set $J$ satisfies
		\[
		c(\delta(J))\geq\frac{2k}{2k+1}c(E(G)).
		\]
		The complements $E(G)-\delta(I_i)$ partition $E(G)$, and each
		of them meets every odd cycle.
	\end{corollary}
	\begin{proof}
		For a homomorphism $v\mapsto A_v$ given by \Cref{thm:main}, we set
		$I_i=\{v:i\in A_v\}$. Each $I_i$ is independent and each vertex
		lies in exactly $k$ of the sets. The two image sets on an edge are
		disjoint, so their union misses exactly one of the $2k+1$ elements.
		Thus the edge crosses exactly $2k$ of the cuts and belongs to
		exactly one of their complements. Averaging gives both weighted
		inequalities. Deleting $E(G)-\delta(I_i)$ leaves a bipartite
		graph with parts $I_i,V(G)-I_i$, proving the last assertion.
	\end{proof}
	
	An edge set of the form $E(G)-\delta(I)$, with $I$ independent,
	is called a \emph{one-sided odd cycle edge cover}.
	Conversely, suppose that $E(G)$ is partitioned into $2k+1$ such covers,
	allowing empty parts. For each $i\in[2k+1]$, let $I_i$ be an independent
	set whose cut is the complement of the $i$th cover, and for each vertex
	$v$ let $A_v=\{i:v\in I_i\}$. On each edge $uv$, the sets $A_u,A_v$
	are disjoint and their sizes sum to $2k$, since the edge belongs to
	exactly one cover. Along an odd cycle this forces all the sets to
	have size $k$, and the same then holds throughout its component.
	Thus $v\mapsto A_v$ gives a homomorphism to $K(2k+1,k)$ on every
	nonbipartite component. Each remaining component maps to a single
	edge of $K(2k+1,k)$.
	
	\subsection{Sharpness of the odd-girth threshold}
\begin{figure}[htbp]
		\centering
		\begin{tikzpicture}[x=.95cm,y=.95cm,
			vertex/.style={circle,draw,fill=white,inner sep=1.5pt,minimum size=14pt,font=\small},
			length/.style={fill=white,inner sep=1pt,font=\footnotesize}]
			\node[vertex] (a) at (-1.6,0) {$a_0$};
			\node[vertex] (c) at (1.6,0) {$a_L$};
			\node[vertex] (b) at (0,2.2) {$b_0$};
			\node[vertex] (d) at (0,.75) {$b_L$};
			\draw (a)--(b)--(c) (a)--(d)--(c);
			\draw[dashed,thick] (a)--node[length,below]{$2k-1$}(c);
			\draw[dashed,thick] (b)--node[length,midway,sloped,above]{$2k-1$}(d);
		\end{tikzpicture}
		\caption{The obstruction $Q_k$. Each dashed edge represents a thread
			of the indicated length. The other four edges have length $1$.}
		\label{fig:kneser-obstruction}
	\end{figure}
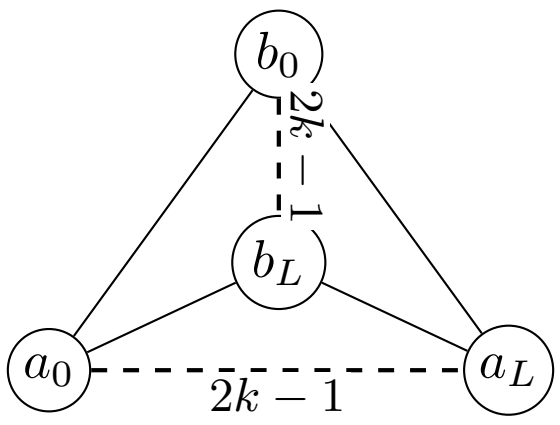

	To see why the odd-girth hypothesis is needed, we construct a subdivision of $K_4$ of odd girth $2k+1$ that does not map to $K(2k+1,k)$.
	\begin{corollary}\label{cor:kneser-threshold}
		For every $k\geq1$, the least odd integer $g$ for which every partial
		$3$-tree of odd girth at least $g$ maps to $K(2k+1,k)$ is $2k+3$.
		There is a planar graph $Q_k$ on $4k$ vertices of odd girth
		$2k+1$, pathwidth three and maximum degree three, with
		$\chi_f(Q_k)\geq 4k/(2k-1)>2+1/k$.
	\end{corollary}
	\begin{proof}
		We obtain $Q_k$ from $K_4$ by replacing two opposite edges by
		paths of length $2k-1$, as in \Cref{fig:kneser-obstruction}.
		It is planar and subcubic and has $4k$ vertices. Its odd girth is
		$2k+1$, since each triangle of $K_4$ becomes a cycle of that length,
		while each four-cycle becomes an even cycle.
		
		The two threads replacing opposite edges are disjoint paths on
		$2k$ vertices each. An independent set meets each path in at
		most $k$ vertices. To reach $k$ it must use an end, since the
		$2k-2$ internal vertices contain at most $k-1$ independent
		vertices. Both ends of one path are adjacent to both ends of the
		other. Thus an independent set has at most $2k-1$ vertices in
		total. Choosing $k$ alternating vertices on one path and $k-1$
		alternating internal vertices on the other gives equality, including
		when $k=1$. It follows that
		\[
		\chi_f(Q_k)\geq \frac{|V(Q_k)|}{\alpha(Q_k)}
		=\frac{4k}{2k-1}>2+\frac1k.
		\]
		A homomorphism to $K(2k+1,k)$ would give $\chi_f(Q_k)\leq 2+1/k$.
		
		For the pathwidth bound, the long threads may be written
		$a_0\cdots a_L$ and $b_0\cdots b_L$, with $L=2k-1$.
		The bags $\{b_0,b_L,a_j,a_{j+1}\}$ for $0\leq j<L$, followed by
		$\{b_L,b_j,b_{j+1}\}$ for $0\leq j<L$, form a path decomposition
		of width at most three. The four short edges are covered in the
		first and last bags of the first sequence. Since $Q_k$ contains
		$K_4$ as a minor, its treewidth is at least three. Thus its
		pathwidth is exactly three.
		Together with \Cref{thm:main}, this proves the threshold claim.
	\end{proof}
	
	\paragraph{How small can the target be?}
	The obstruction $Q_k$ establishes the least sufficient odd girth for this target.
	Whether a proper subgraph of the target still bounds $\mathcal T_{3,2k+3}$
	is a different question, which we answer in \Cref{sec:kneser-edge-image}.

	\subsection{Sharpness of the fractional chromatic bound}\label{sec:sharp-chain}
	
	We next keep the odd girth at least $2k+3$ and construct graphs whose fractional chromatic numbers approach $2+1/k$. For a positive integer $k$, we write $L=2k+1$. The graph $G_0$ is
	a path on three vertices. In each $G_i$ we distinguish a path
	$xyz$ on three vertices. To form $G_{i+1}$, we add a vertex $u$
	adjacent to $x,z$ and a path $p_0p_1\cdots p_L$ of length $L$
	from $p_0=u$ to $p_L=y$, whose internal vertices are outside
	$G_i$. The distinguished path of $G_{i+1}$ is $p_0p_1p_2$.
	
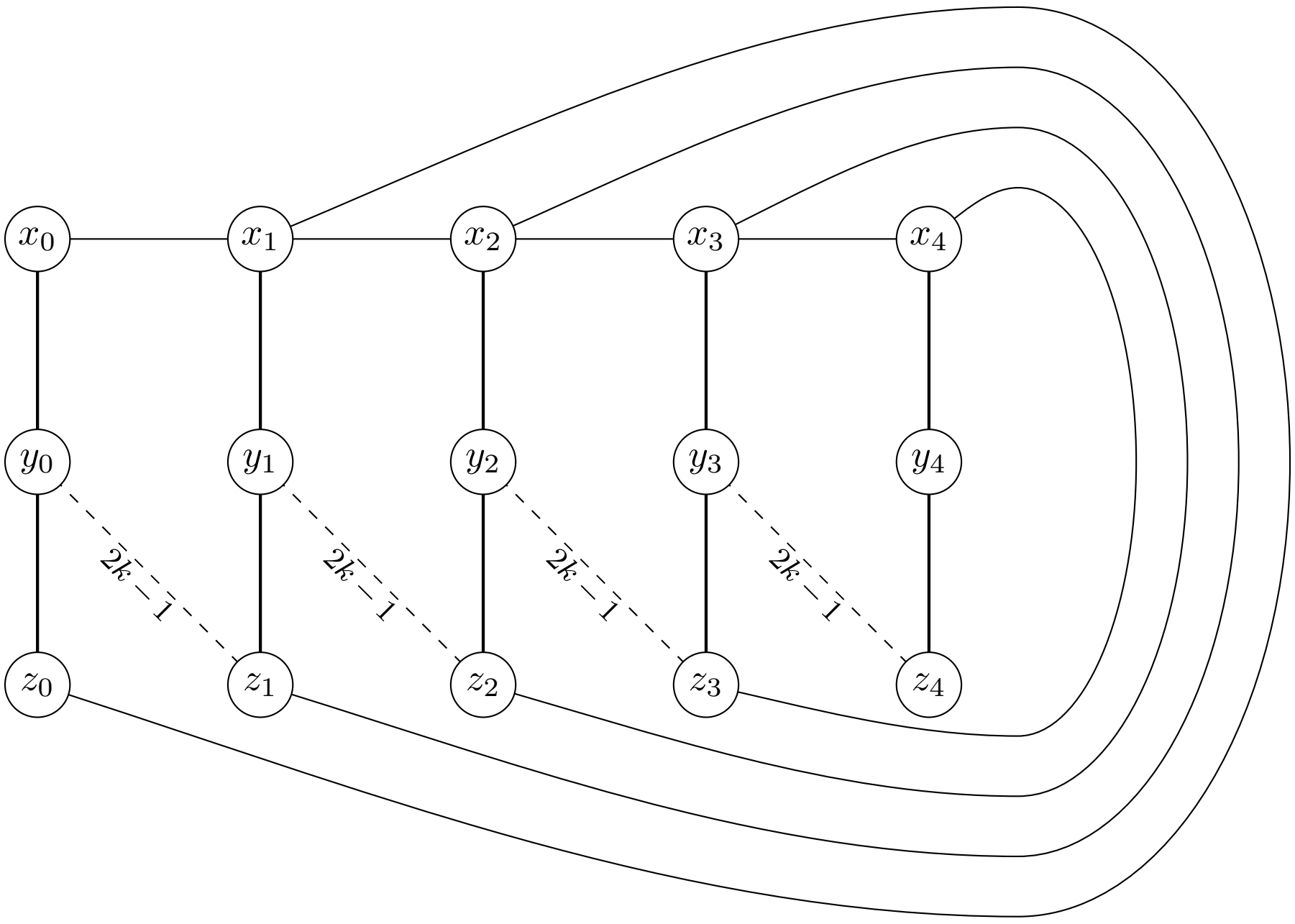
\begin{figure}[htbp]
		\centering
		\begin{tikzpicture}[x=2.05cm,y=2.05cm,
			sharp vertex/.style={circle,draw,fill=white,inner sep=0pt,minimum size=17pt,font=\small},
			path length/.style={midway,sloped,below,fill=white,inner sep=1pt,font=\scriptsize}]
			\foreach \i in {0,...,4}{
				\coordinate (x\i) at (\i,2);
				\coordinate (y\i) at (\i,1);
				\coordinate (z\i) at (\i,0);
				\draw[thick] (x\i)--(y\i)--(z\i);
			}
			\foreach \i/\j in {0/1,1/2,2/3,3/4}{
				\draw (x\i)--(x\j);
				\draw[dashed] (y\i)--node[path length]{$2k-1$}(z\j);
			}
			\foreach \i/\j in {0/1,1/2,2/3,3/4}{
				\pgfmathsetmacro{\h}{.23+.27*(3-\i)}
				\pgfmathsetmacro{\r}{.53+.23*(3-\i)}
				\pgfmathsetmacro{\v}{1+\h}
				\draw (x\j)
				.. controls ({\j+.32*(4.4-\j)},{2+.43*\h})
				and ({4.4-.35*(4.4-\j)},{2+\h}) .. (4.4,{2+\h})
				.. controls ({4.4+.5523*\r},{2+\h})
				and ({4.4+\r},{1+.5523*\v}) .. ({4.4+\r},1)
				.. controls ({4.4+\r},{1-.5523*\v})
				and ({4.4+.5523*\r},{-\h}) .. (4.4,{-\h})
				.. controls ({4.4-.35*(4.4-\i)},{-\h})
				and ({\i+.32*(4.4-\i)},{-.43*\h}) .. (z\i);
			}
			\foreach \i in {0,...,4}{
				\node[sharp vertex] at (x\i) {$x_{\i}$};
				\node[sharp vertex] at (y\i) {$y_{\i}$};
				\node[sharp vertex] at (z\i) {$z_{\i}$};
			}
		\end{tikzpicture}
		\caption{$G_4$ in the plane}
		\label{fig:sharp-chain}
	\end{figure}

	\Cref{fig:sharp-chain} shows how the distinguished path changes during the first four steps. The bold path $x_i y_i z_i$ is the distinguished path of $G_i$. At step $i+1$, the new vertex $x_{i+1}$ is adjacent to $x_i$ and $z_i$. The path from $x_{i+1}$ to $y_i$ starts with the next distinguished path and continues for $2k-1$ edges, shown dashed. The edges $z_i x_{i+1}$ run around the right of the drawing.
	
	\begin{proposition}\label{prop:sharp-chain}
		For $i\geq1$, the graph $G_i$ is planar, has pathwidth at most three,
		maximum degree at most four, and odd girth $2k+3$. Moreover,
		\[
		|V(G_i)|=(2k+1)i+3,\qquad \alpha(G_i)=ki+2,
		\]
		and
		\[
		\chi_f(G_i)=\chi_c(G_i)=\frac{(2k+1)i+2}{ki+1}.
		\]
		In particular, $G_i$ admits a homomorphism to $C_{2k+1}$.
	\end{proposition}
	\begin{proof}
		\emph{Structure.}
		Each step adds $L$ vertices, so $|V(G_i)|=Li+3$. We maintain a
		path decomposition ending in a bag containing the distinguished
		path $xyz$, starting with the bag $\{x,y,z\}$ for $G_0$.
		At the next step we append $\{x,y,z,u\}$ to cover $ux,uz$, then
		$\{u,p_h,p_{h+1}\}$ for $h=L-1,L-2,\ldots,1$, with $p_L=y$.
		These bags follow the added path back from $y$ to $u$, keeping
		each vertex in consecutive bags. The last bag contains
		$up_1p_2$, and every bag has size at most four.
		Only the old vertices $x,y,z$ gain a neighbour at this step. After the first step, the
		vertices in these three positions have degrees $3,2,2$, respectively,
		before their next use. Each then leaves the distinguished path, so
		the maximum degree is at most four.
		
		For planarity, we keep $xyz$ consecutive on a face boundary.
		In that face we draw $xuz$ next to $xyz$, then draw the added
		path from $u$ to $y$ between them. This places $up_1p_2$
		consecutively on a face boundary for the next step. In the
		subgraph formed before adding the path, mapping $u$ to $y$
		is a homomorphism to the old graph, so it has no shorter odd
		cycle. A cycle using the added path uses all $L$ of its edges
		and at least two more, since $u,y$ are nonadjacent. With
		$yxu$ the path forms an odd cycle of length $L+2=2k+3$.
		
		We write $x_0y_0z_0$ for the initial path. In every $G_i$ with $i\geq1$,
		the vertices $x_0,z_0$ have the same neighbourhood. For
		$J_i=G_i-z_0$, sending $z_0$ to $x_0$ and fixing all other vertices
		gives a homomorphism to $J_i$. The graph $J_1$ is $C_{L+2}$, and
		subsequent steps use the same construction. Thus $|V(J_i)|=Li+2$.
		
		\emph{Independence numbers.}
		We show inductively that $\alpha(J_i)=ki+1$ and that an independent
		set avoiding the distinguished path has size at most $ki$. Both
		bounds hold on $J_1=C_{2k+3}$, where deleting the distinguished
		path leaves a path on $2k$ vertices. The new vertices at one step
		induce a path on $2k+1$ vertices. Its unique independent
		$(k+1)$-set contains both ends, so choosing it forces the old
		set to avoid $x,y,z$. Otherwise at most $k$ new vertices are used.
		This gives the ordinary upper bound. Avoiding the new distinguished
		path leaves only $2k-2$ consecutive new vertices and gives the
		second bound. Adding $p_1,p_3,\ldots,p_{2k-1}$ to a maximum old set
		attains the ordinary bound. Finally $\alpha(G_i)\leq\alpha(J_i)+1$,
		and starting with $\{x_0,z_0\}$ and adding the same $k$ vertices at
		each step gives equality.
		
		\emph{Circular colouring.}
		We maintain a Hamiltonian cycle of $J_i$ on which its distinguished
		path is consecutive. In passing to $J_{i+1}$, we replace its cycle edge
		$xy$ by the path $xup_1\cdots p_L$, where $p_L=y$. The old edge
		$xy$ and the new edge $uz$ become chords. Inductively, every chord
		has a cycle arc of length $Lj+1$, for some $1\leq j\leq i-1$,
		which contains the first edge of the distinguished path. Indeed,
		each old such arc gains $L$ edges, and each of the two new chords
		has an arc of length $L+1$ containing $up_1$.
		
		With $n=Li+2$ and $q=ki+1$, we number the vertices around the
		Hamiltonian cycle from $0$ to $n-1$ and assign vertex $h$ the
		colour $hq$ modulo $n$.
		Since $Lq=kn+1$, a cycle edge has colour difference $q$, while a
		chord with the arc just described has difference $q+j$, up to sign.
		These differences lie between $q$ and $n-q$, because $n-2q=i$.
		This is an $(n,q)$-circular colouring. Consequently
		\[
		\frac{n}{q}=\frac{|V(J_i)|}{\alpha(J_i)}
		\leq\chi_f(J_i)\leq\chi_c(J_i)\leq\frac{n}{q}.
		\]
		The homomorphisms in both directions give the same chromatic numbers
		for $G_i$. Since their common value is less than $2+1/k$, $G_i$ maps to
		$C_{2k+1}$.
	\end{proof}
	
	Since $((2k+1)i+2)/(ki+1)$ tends to $2+1/k$, the fractional
	bound is sharp within this class.
	For $k=1$, the graphs $J_i$ attain the bound
	$3|V(J_i)|/(|V(J_i)|+1)$ of
	Dvo\v{r}\'ak, Sereni and Volec~\cite[Theorem~2]{DSV15}
	for triangle-free planar graphs of maximum degree at most four.
	This extremal value is also achieved by the examples of Jones
	discussed in~\cite{DSV15}.
	
	Hu, Li and Wang~\cite{HLW26} recently obtained the same bound for
	all triangle-free planar graphs. Their preprint also proves that
	an $n$-vertex planar graph of girth at least $2k+3$ has fractional
	chromatic number at most $(2k+1)n/(kn+1)$.
	The result in \Cref{thm:main} addresses the odd-girth version on
	partial $3$-trees: shorter even cycles are allowed, and the
	conclusion is a homomorphism to a fixed Kneser graph.
	
	\subsection{Minimality of the odd Kneser target}\label{sec:kneser-edge-image}
	
	The examples in \Cref{prop:sharp-chain} approach the fractional bound
	and map to $C_{2k+1}$. We now seek a partial $3$-tree for which every homomorphism uses every edge of the
	odd Kneser graph. We first show how using one vertex of the target forces the use of its incident edges.

	The next lemma shows that extension across weighted $4$-cliques forces every
	Kneser edge incident with any set that occurs. Throughout the proof,
	$n=k+1$, $g=2n+1$, $\Omega=[2k+1]$ and $d(A,B)=|A-B|$.
	
	\begin{lemma}\label{lem:kneser-forced-neighbours}
		Suppose a nonempty family of realizations in $K(2k+1,k)$ is closed
		under extension as in \Cref{G-base-form}. If $A$ occurs in the family,
		then every $k$-set disjoint from $A$ occurs with $A$ on an edge
		labelled $n$.
	\end{lemma}
	\begin{proof}
		Here an edge occurs if it belongs to a triangle realization in the
		family. Suppose an edge with label $p$ occurs with end images $A_1,A_2$.
		For every wide labelled triangle with a specified edge of label $p$, the family
		contains a realization assigning $A_1,A_2$ to the respective ends of that edge. Indeed, we put $h=\lceil n/2\rceil$.
		For every $r\in[n]$, the triangle $(h,h,r)$ is wide by
		\Cref{A-relabelling}. Starting with a triangle containing the edge,
		we adjoin a vertex with all three new labels $h$. On the bag formed
		by this vertex and the fixed ends, we can now prescribe the desired
		labels to the two ends and label $h$ to the new vertex.
		
		For a fixed $y\in U=\Omega-A$, the neighbour we seek is $Z=U-\{y\}$.
		For an occurring edge from $A$ to $V$ with label $p$, define
		\[
		W(V,p)=
		\begin{cases}
			V-A &\text{if }p=d(A,V),\\
			U-V &\text{if }p=d(A,V)+1.
		\end{cases}
		\]
		The two sizes are $p$ and $n+1-p$, respectively. We first show
		that some $W(V,p)$ contains $y$. We start with a cycle of length $g$,
		triangulate it by chords from one of its vertices, and join all its
		vertices to an apex with image $A$. Each spoke has label $h$.
		Each rim edge and chord is labelled by half the length of the even arc
		between its ends along the cycle. In particular, the rim edges have
		label $n$. Every triangle on the rim is wide, since its expansion
		maps to $C_g$ along the two arcs for each edge. The triangles through
		the apex have labels $(h,h,r)$. An extension with all three new labels
		$h$ first gives a spoke at $A$. By the preceding paragraph we can
		realize the first triangle on that spoke with the next rim vertex.
		We then follow the triangulation, extending across one $4$-clique
		at a time while keeping $A$ fixed.
		
		Consecutive rim sets are disjoint, so two consecutive sets cannot
		both contain $y$. Since the rim is odd, some consecutive sets $V,V'$
		both omit $y$. They partition $\Omega-\{y\}$, so
		$d(A,V)+d(A,V')=k$. As $2h>k$, at least one of their spoke labels
		exceeds its set distance by $1$. Its set $W$ contains $y$.
		
		Among the occurring edges at $A$, we choose one for which $y\in W$ and $s=|W|$ is
		as small as possible. If $s=1$, either its other end is $Z$ and its
		label is $n$, or its other end differs from $A$ by exchanging one
		element for $y$. In the latter case we realize the triangle with the
		other two labels $n$. Its third set is disjoint from both ends, and
		their unique common neighbour is $Z$.
		
		Assume now that $s\geq2$, and put $i=s-1$ and $j=n-i$. Both are
		positive. We claim that there is an occurring triangle $A,B,C$ with
		\[
		s_{AB}=j,\qquad s_{AC}=i,\qquad s_{BC}=n,\qquad
		B\mathbin{\dot\cup} C=\Omega-\{y\},\qquad d(A,B)=j-1.
		\]
		First suppose that the minimizing edge has its label $1$ above its
		distance. We denote its other end by $B$. Its label is $j$ and
		$|U-B|=i+1$. We realize the triangle with $s_{AC}=i$ and
		$s_{BC}=n$. The set $C$ is disjoint from $B$, and $d(A,C)\leq i$.
		Thus $C$ must omit one of the $i+1$ elements of $U-B$ and contain
		the other $i$, giving $d(A,C)=i$. If $y\in C$, then $W(C,i)=C-A$
		is smaller than $s$ and contains $y$. Consequently the omitted
		element is $y$. This also proves that for this fixed edge $A,B$,
		\emph{every} such extension in the family has the same third set $C$.
		
		In the other case the minimizing edge has label $s=d(A,R)$, where $R$
		is its other end and $y\in R-A$. We realize a triangle with labels
		$i$ on $AC$ and $1$ on $RC$. Since $s=i+1$, equality holds in the
		triangle inequality for the set distances. Thus $C$ is obtained from
		$R$ by exchanging an element of $R-A$ for one of $A-R$, and
		$d(A,C)=i$. Minimality again gives $y\notin C$, so $R-C=\{y\}$.
		We extend $A,R,C$ with labels $j,n,n$, respectively. The new set
		is $B=\Omega-(C\cup\{y\})$, and $d(A,B)=j-1$. Now $U-B$ has size
		$s$ and contains $y$, so the uniqueness just established applies
		to this edge $A,B$ as well.
		
		The sets $P=A\cap B$ and $Q=B-A$ have sizes $i$ and $j-1$, respectively. We extend
		$A,B,C$ by a set $D$ with labels $1,j,i+1$, respectively. If $D$
		contains $y$, its edge to $A$ gives $W(D,1)=\{y\}$, contrary to
		$s\geq2$. Hence $d(B,D)+d(C,D)=k$. The two labels give lower bounds
		$j-1$ and $i$ whose sum is $k$, so $d(B,D)=j-1=d(B,A)$.
		We show that $B\cap D=P$. If $D\ne A$, then $D=A-\{u\}+\{z\}$,
		where the exchange preserves the size of the intersection with $B$.
		If $u,z\in B$, we extend $A,B,D$ with labels $n,i,n$.
		The new set, disjoint from $A,D$, must be $U-\{z\}$. As $z\in Q$,
		its distance from $B$ is $i+1$, too large for label $i$.
		Thus the exchange leaves $B\cap D=P$.
		
		Next we extend $A,B,D$ by $E$ with labels $j,1,j+1$.
		Since $d(B,D)=j-1$, the conditions $d(B,E)\leq1$ and $d(D,E)\geq j$
		force $E=B-\{x\}+\{v\}$ with $x\in B\cap D=P$ and
		$v\notin B\cup D$. We extend $A,B,E$ with labels $i,n,n$.
		By uniqueness on $A,B$, the new set is $C$, so $E$ is disjoint from
		$C$. This forces $v=y$, and $E\cap U=Q\cup\{y\}$.
		
		Finally we extend the same triangle $A,B,E$ with labels $n,i,i+1$.
		The new set is disjoint from $A$ and hence has the form
		$F=U-\{w\}$. Its distance from $B$ is $i$ if $w\notin Q$ and $i+1$
		otherwise. Its distance from $E$ is $i$ if $w\in Q\cup\{y\}$ and
		$i-1$ otherwise. The labels $i$ and $i+1$ therefore force
		$w\notin Q$ and $w\in Q\cup\{y\}$, respectively. Thus $F=Z$,
		as required. All the extensions used above are wide by
		\Cref{A-relabelling}, using $i+j=n$ and $g=2n+1$.
	\end{proof}
	
	\begin{theorem}\label{thm:kneser-edge-image}
		For every $k\geq1$, there is a connected partial $3$-tree $G$ of odd girth
		exactly $2k+3$ such that every homomorphism $G\to K(2k+1,k)$ is
		surjective on edges, and hence on vertices. For $k=1,2$, $G$ can
		be chosen planar.
	\end{theorem}
	\begin{proof}
		The odd Kneser graph $K=K(2k+1,k)$ is connected, since any two
		$k$-sets differing by one exchange have a common neighbour.
		Starting at any occurring set, \Cref{lem:kneser-forced-neighbours}
		therefore gives every edge of $K$ with label $n$. The odd thread of
		an edge with this label has length $g-2n=1$.
		
		We construct $G$ starting from a triangle with all three labels $1$.
		In each round, on every triangle first formed in the previous round
		we attach one new vertex for each choice of the three incident labels
		that makes the resulting $4$-clique wide. The initial triangle counts
		as round zero. We take $G$ to be the $g$-expansion after
		$(n|V(K)|)^3$ rounds. By \Cref{G-expansion}, $G$ is a connected
		partial $3$-tree of odd girth exactly $g$.
		
		To see why this number of rounds suffices, we fix $e\in E(K)$ and consider
		the same construction from each possible wide root triangle. The root
		assignments in $K-e$ that extend through $d$ rounds form a decreasing
		family as $d$ increases. If two successive families agree, the common
		family is closed under extension. Indeed, every wide choice of the
		three new labels occurs, and each of the three new triangles carries
		the construction for one fewer round. A nonempty closed family in $K-e$,
		viewed in $K$, would force $e$ with label $n$, which requires the edge
		$e$ itself. Thus every round removes at least one assignment until
		none remains. There are at most $(n|V(K)|)^3$ initial assignments,
		counting the three labels and three images on an ordered triangle.
		Hence $G$ does not map to $K-e$. This holds for every $e$, and
		\Cref{thm:main} supplies a homomorphism to $K$.
		
		For $k=1$, the cycle $C_5$ has the asserted property, since deleting
		an edge of $K_3$ leaves a bipartite graph. A planar construction for
		$k=2$ is given in \Cref{app:planar-petersen-image}.
	\end{proof}
	
	In the general construction, three attachments on the same triangle
	already give a subdivision of $K_{3,3}$ in the expansion. For $k\geq3$,
	we do not know whether the graph in \Cref{thm:kneser-edge-image} can
	always be chosen planar.

	\subsubsection{A planar graph using every Petersen edge}\label{app:planar-petersen-image}
	
	For the Petersen graph $P=K(5,2)$, we write $ij$ for the vertex $\{i,j\}$.
	Let $H$ be obtained from $P$ by deleting the edge joining $12$ to $34$.
	We first construct a plane graph with a distinguished edge $uv$ such that
	no homomorphism to $H$ sends $(u,v)$ to $(12,35)$. We then use copies of this
	graph to force every Petersen edge to occur.
	
	Each row starts with a triangle $v_1v_2v_3$ rooted at $(v_1,v_2)$.
	The third column lists the labels on $v_1v_2,v_1v_3,v_2v_3$.
	An entry $abc[rst]$ places the next vertex in the triangular region
	$v_av_bv_c$ and joins it to those vertices with labels $r,s,t$.
	Along each edge so constructed, including the initial three, we attach
	a fresh copy of each earlier row with the same root label in both
	orders of its ends. Only the edge is shared. We then take the
	$7$-expansion.
	
	\begin{center}
		\small
		\begin{tabular}{@{}c@{\quad}c@{\quad}c@{\quad}l@{\quad}l@{}}
			\toprule
			Row & Root images & Triangle & Insertions & Assignments\\
			\midrule
			$1$ & $(12,12)$ & $123$ &
			\shortstack[l]{$123[231],\ 134[212],\ 135[321],$\\
				$145[322],\ 457[131]$} & $2,4,20,12,8,0$\\
			$2$ & $(15,25)$ & $133$ & $123[331]$ & $1,0$\\
			$3$ & $(12,15)$ & $211$ & $123[322],\ 134[331],\ 234[123]$ & $2,4,2,0$\\
			$4$ & $(12,35)$ & $321$ & $123[312],\ 134[231]$ & $3,2,0$\\
			\bottomrule
		\end{tabular}
	\end{center}
	
	Each insertion uses an available triangular region. Gluing along an
	edge preserves planarity and treewidth at most three, since we can join
	bags containing its ends. Expanding the edges also preserves these
	properties. Every triangle in each initial piece satisfies the label
	inequalities of \Cref{A-relabelling}, so its expansion has odd girth
	seven by \Cref{G-expansion}. This persists under gluing along a labelled
	edge. In either piece a path between the shared ends is at least as
	long as the shared thread of its parity, since together with the other
	thread it gives an odd closed walk. On an odd cycle crossing between
	the pieces, we can thus replace the path on one side by a shared thread
	and obtain an odd closed walk of no greater length on the other side.
	The two threads themselves give a $7$-cycle.
	
	To check the root images, let $N^m(x)$ be the set of ends of walks
	of length $m$ from $x$ in $H$. For a label $p$ the permitted images
	from $x$ form $R_p(x)=N^{2p}(x)\cap N^{7-2p}(x)$.
	The attached copies allow us to delete from $R_p$ each pair already
	excluded at label $p$, in both orders and under every permutation of
	$[5]$ preserving the deleted edge.
	The last column counts the assignments satisfying these conditions,
	first on $v_1,v_2,v_3$ and then after each insertion. With root images
	$x_1,x_2$ fixed and triangle labels $p,q,r$, the choices for $x_3$
	form $R_q(x_1)\cap R_r(x_2)$ provided $x_2\in R_p(x_1)$.
	For an entry $abc[rst]$, each assignment has one continuation for each
	element of $R_r(x_a)\cap R_s(x_b)\cap R_t(x_c)$. For instance, in
	row~2 both new vertices must be $34$, the unique common neighbour of
	$15$ and $25$. Their joining edge has label $1$, for which row~1
	already excludes $(34,34)$. The final count is zero in each row.
	
	In row~4 the distinguished edge has label $3$, so its expansion
	contains the ordinary edge $uv$. Suppose a homomorphism to $P$ maps
	$(u,v)$ to $(a,b)$. For any other neighbour $c$ of $a$, some
	permutation of $[5]$ takes $(a,b,c)$ to $(12,35,34)$. Indeed, the
	three neighbours of $a$ correspond to the three choices of an element
	to omit from $[5]-a$. If the homomorphism missed $ac$, the permutation
	would give exactly the map to $H$ excluded by row~4. Thus every edge
	incident with $a$ occurs in the image.
	
	Starting with one edge, we attach row~4 in both orders along every
	current edge, identifying just the ordinary edge $uv$ of its expansion.
	We do this three times. The result is a planar partial $3$-tree of odd
	girth seven. Indeed, an odd cycle crossing an ordinary edge of attachment
	uses an even path that already forms an odd cycle with that edge.
	In any homomorphism to $P$, one round supplies every edge incident with
	either end of an edge already in the image. Every vertex of $P$ is at
	distance at most two from the image of the initial endpoint, since
	intersecting pairs have a common neighbour. Three rounds therefore
	supply every Petersen edge.

\section{Fractional chromatic bounds at general treewidth}\label{sec:larger-width}

For $t\geq2$ and odd $g\geq3$, let $F_f(t,g)$ be the supremum of
$\chi_f(G)$ over the graphs $G$ in $\mathcal T_{t,g}$. At treewidth two,
Goddard and Xu~\cite{GX16} proved that $F_f(2,g)=2+2/(g-1)$.
At treewidth three, \Cref{thm:main,prop:sharp-chain} give
$F_f(3,g)=2+2/(g-3)$ for odd $g\geq5$.
When the treewidth also varies, the following bounds give the order
of $F_f(t,g)-2$ with absolute constants.

\begin{proposition}\label{prop:frac-width}
There are absolute constants $c,C,D>0$ such that, for every integer $t\geq2$
and every odd integer $g\geq3$ satisfying $g\geq D\log(t+1)$,
\[
 2+c\frac{\log(t+1)}{g}\leq F_f(t,g)\leq
 2+C\frac{\log(t+1)}{g}.
\]
The lower bound also holds when the supremum is taken over graphs of
pathwidth at most $t$.
\end{proposition}

\begin{proof}
For the upper bound, let $G\in\mathcal T_{t,g}$ and let $\Delta=(g-3)/2$.
A vertex set of diameter at most $\Delta$, measured in $G$, induces a
bipartite graph. Indeed, if $x$ belongs to the set, the parities of the
distances from $x$ give a bipartition. An edge joining vertices at
distances of the same parity would give an odd closed walk of length
at most $2\Delta+1<g$.

The partition theorem of Filtser et al.~\cite[Theorem~1.2]{FFIKLMZ25}
gives, in each component of $G$, a random partition into sets of diameter
at most $\Delta$. For some absolute constant $b$, the probability that
a vertex and all its neighbours belong to the same part is at least
$p=\exp(-b\log(t+1)/\Delta)$. Here $D$ is sufficiently large that a
ball of radius one is in the range of the theorem. The vertices having
this property induce a bipartite graph, since each of its edges lies in
one part. Given the partition, we choose one side of a bipartition of
this induced graph with probability $1/2$. The resulting independent
set contains each vertex of $G$ with probability at least $p/2$.
Giving each independent set its probability multiplied by $2/p$ yields
a fractional colouring. Since $g\geq D\log(t+1)$ and $\Delta=(g-3)/2$,
its total weight is at most $2+C\log(t+1)/g$ for an absolute $C$.

For the lower bound we use a sparse graph in which fewer than half the
vertices form an independent set. Replacing every edge by a path of the same odd length increases the
girth while preserving the difference between the order of the graph
and twice its independence number.
For sufficiently large $N=t-1$, the probabilistic construction of
Erd\H{o}s~\cite{Erdos59} gives a graph $H$ with
\[
 |V(H)|\geq 11N/12,\qquad |E(H)|\leq64N,\qquad
 \alpha(H)\leq N/3,
\]
and girth at least $h=\lfloor(\log_{32}N)/2\rfloor$.
Indeed, in the random graph on $N$ vertices with edge probability $32/N$,
the expected number of independent sets of size $m=\lceil N/3\rceil$ is at
most $2^N\exp(-32\binom m2/N)=o(1)$. The expected numbers of edges
and of cycles of length less than $h$ are at most $16N$ and
$\sum_{j=3}^{h-1}32^j/(2j)\leq\sqrt N$, respectively. By Markov's
inequality there is a graph with no independent set of size $m$, at most
$64N$ edges and at most $N/12$ such cycles. Deleting a vertex from each
of these cycles gives $H$.

Let $2s+1$ be the least positive odd integer with $(2s+1)h\geq g$.
Replacing each edge of $H$ by a path of length $2s+1$ gives a graph $G$
of girth at least $g$. It has a path decomposition in which each bag
contains $V(H)$ and at most two additional vertices. Indeed, the internal
vertices of each path can be introduced in their order on the path,
one path after another. Thus $G$ has pathwidth at most $N+1=t$.

Replacing an edge $uv$ by a path $uxyv$ increases the independence
number by one. Every independent set in the original graph extends by
$x$ or $y$. Conversely, from any independent set in the new graph
we may delete its internal vertex if it has one, or one of $u,v$ if
it has both, to get an independent set in the original graph. Hence
$\alpha(G)=\alpha(H)+s|E(H)|$ and $|V(G)|-2\alpha(G)=|V(H)|-2\alpha(H)$.
It follows that
\[
 \chi_f(G)-2\geq\frac{|V(G)|-2\alpha(G)}{\alpha(G)}
 \geq\frac{N/4}{N/3+64sN}\geq\frac{1}{256(s+1)}.
\]
As $g\geq h$, the minimality of $s$ gives $s+1\leq2g/h$. Since $h$
has order $\log(t+1)$, this proves the lower bound for large $t$.
For the finitely many smaller $t\geq2$, the cycle $C_g$ has pathwidth
two and fractional chromatic number $2+2/(g-1)$. Decreasing $c$ if
necessary gives the assertion for all $t$.
\end{proof}

	\section*{Acknowledgments}
	Meirun Chen acknowledges support from the Fujian Provincial Department of
	Science and Technology (grants 2024J011197).
	Reza Naserasr acknowledges support from the French government's
	Investissement d'Avenir programme, administered by the Agence nationale
	de la recherche, through the \'Emergence programme (ANR-18-IdEx-0001).
	Shahla Nasserasr acknowledges partial support from the U.S. National
	Science Foundation (grant DMS-2532732).
	\par

	\section*{Declaration on the use of AI}
	The main ideas of this paper grew out of our earlier work.
	Discussions with AI and computations carried out with its assistance
	were instrumental in identifying the role of the majority set in our
	proof for $K(2k+1,k)$. We also used AI to help prepare the \LaTeX{} source.

	\newgeometry{left=15mm,right=15mm,top=14mm,bottom=15mm}
	\pdfbookmark[1]{Glossary of symbols and notation}{glossary-symbols}
	\section*{Glossary of symbols and notation}\label{glossary:notation}
	\begingroup
	\fontsize{9.5}{10.9}\selectfont
	\setlength{\tabcolsep}{4pt}
	\setlength{\extrarowheight}{.55pt}
	\setlength{\arrayrulewidth}{.32pt}
	\renewcommand{\arraystretch}{1.03}
	\newcommand{\glossrule}{\noalign{{\color{black!42}\hrule height .35pt}}}
	\newcommand{\glossentry}[2]{#1 & #2\tabularnewline[.4pt]\glossrule}
	\newcommand{\glossgroup}[1]{%
		\multicolumn{2}{@{}l@{}}{\begingroup\setlength{\fboxsep}{1.4pt}%
		\colorbox{black!9}{\makebox[\dimexpr\linewidth-2\fboxsep\relax][l]{%
		\hspace{2.6pt}\strut #1}}\endgroup}\tabularnewline\glossrule}
	\noindent\begin{tabular}{>{\raggedright\arraybackslash}p{.205\linewidth}%
		!{{\color{black!40}\vrule width .32pt}}%
		>{\raggedright\arraybackslash}p{\dimexpr.795\linewidth-4\tabcolsep-.32pt\relax}}
	\noalign{{\color{black!75}\hrule height .7pt}}
	\textbf{Notation} & \textbf{Meaning}\tabularnewline
	\noalign{{\color{black!75}\hrule height .6pt}}
	\glossgroup{\textbf{Graph classes, targets and weighted cliques}}
	\glossentry{$\mathcal T_{t,g}$, $\operatorname{og}(G)$}
		{Graphs $G$ of treewidth at most $t$ and odd girth $\operatorname{og}(G)\ge g$, with $\operatorname{og}(G)=\infty$ for bipartite $G$.}
	\glossentry{$F_f(t,g)$}
		{Supremum of $\chi_f(G)$ over $G\in\mathcal T_{t,g}$.}
	\glossentry{$K(p,q)$, $P$}
		{Kneser graph on the $q$-subsets of $[p]$, adjacent when disjoint. $P=K(5,2)$ is the Petersen graph.}
	\glossentry{$PC(2k)$}
		{Projective cube on complementary pairs of subsets of $[2k+1]$. An edge changes one element.}
	\glossentry{$X_g(T)$}
		{The $g$-expansion. For $g=2\ell+1$, each edge of weight $p\in[\ell]$ becomes two paths of lengths $p$ and $g-p$ with the same ends. All internal vertices are new and distinct.}
	\glossentry{$g$-wide}
		{A weighted graph $T$ is $g$-wide if $X_g(T)$ has odd girth at least $g$.}
	\glossentry{Realization in $B$}
		{An assignment $\varphi:V(T)\to V(B)$ that extends to a homomorphism $X_g(T)\to B$.}
	\glossentry{$t$-bag, $\mathcal F(Y)$}
		{A $t$-bag $Y$ omits one vertex of a $(t+1)$-clique. The families $\mathcal F(Y)$ are closed if each member extends across every containing $g$-wide $(t+1)$-clique with all bag restrictions in the families.}
	\glossentry{$\Delta$}
		{The parts in the random partition used in \Cref{prop:frac-width} have diameter at most $\Delta=(g-3)/2$.}
	\glossgroup{\textbf{Triangles in the odd Kneser graph}\quad $g=2k+3$, \ $\Omega=[2k+1]$, \ $A_i$ is the image of $v_i$}
	\glossentry{$s_{ij}\in[k+1]$}
		{On an original edge, half the even thread length. Target pairs and reduced edges also allow $s_{ij}=0$. The edge weight is $\min\{2s_{ij},g-2s_{ij}\}$.}
	\glossentry{$d(A_i,A_j)$}
		{The set distance $|A_i-A_j|$.}
	\glossentry{$\varepsilon_{ij}$, $\varepsilon$}
		{Edge excess $\varepsilon_{ij}=s_{ij}-d(A_i,A_j)\in\{0,1\}$. Total excess $\varepsilon=\varepsilon_{12}+\varepsilon_{13}+\varepsilon_{23}$.}
	\glossentry{$M$, $b$}
		{The majority set $M$ consists of the elements in at least two of the three sets, and $b=k-|M|$.}
	\glossentry{Balanced triangle}
		{A realized triangle satisfying one of the four majority and excess conditions in \eqref{eq:R}.}
	\glossentry{Flat triangle}
		{$s_{ih}+s_{jh}=s_{ij}$. For $b=-1$ and sole excess on $ij$, flatness means $A_h\subseteq A_i\cup A_j$ \eqref{eq:flat}.}
	\glossentry{$C_0,C_i,\oplus$}
		{$C_0$ consists of elements in all three sets and those in none. In $C_i=A_i\oplus M$ only $A_i$ differs in membership from the other two. The symbol $\oplus$ denotes symmetric difference.}
	\glossentry{$a_q,R_i,r$}
		{$a_q$ is the maximum number of disjoint complementary pairs in $C_q$. Each $A_i$ contains one member of each pair. Its unpaired part $R_i$ has size $r$.}
	\glossentry{$W_q,x_q$}
		{The cuts for a $C_q$-pair have coefficients $W_q-x_q$ (member in $M$) and $x_q$ (outside $M$) \eqref{eq:cut-parameters}.}
	\glossentry{$k',q_i$}
		{After pair removal, each set has size $k'$ and the label on $v_iv_4$ is $q_i=s'_{i4}$.}
	\glossentry{$W(V,p)$}
		{With $U=\Omega-A$, this is $V-A$ at $p=d(A,V)$ and $U-V$ at $p=d(A,V)+1$ (\Cref{lem:kneser-forced-neighbours}).}
	\glossgroup{\textbf{Constructions and edge covers}}
	\glossentry{$Q_k$}
		{Graph obtained from $K_4$ by replacing two opposite edges by paths of length $2k-1$.}
	\glossentry{$G_i,J_i$}
		{$G_i$ is the chain in \Cref{sec:sharp-chain}, and $J_i=G_i-z_0$.}
	\glossentry{$ij$}
		{The vertex $\{i,j\}$ of the Petersen graph $K(5,2)$.}
	\glossentry{$N^m(x),R_p(x)$}
		{$N^m(x)$ is the set of ends of length-$m$ walks from $x$, and $R_p(x)=N^{2p}(x)\cap N^{7-2p}(x)$.}
	\glossentry{$abc[rst]$}
		{Insertion joining a new vertex to $v_a,v_b,v_c$ with labels $r,s,t$, respectively (\Cref{app:planar-petersen-image}).}
	\glossentry{$\delta(I),I_i$}
		{For an independent set $I$, the set $E(G)-\delta(I)$ is a one-sided odd cycle edge cover. In a Kneser colouring $v\mapsto A_v$, the $i$th independent set is $I_i=\{v:i\in A_v\}$.}
	\end{tabular}\par
	\endgroup
	\restoregeometry
	
	\begingroup
	\linespread{.965}\small
	\let\originalthebibliography\thebibliography
	\renewcommand{\thebibliography}[1]{\originalthebibliography{#1}%
		\setlength{\itemsep}{.65pt plus .25pt minus .2pt}\setlength{\parsep}{0pt}}

	\endgroup

	\end{document}